\documentclass{article}
\usepackage{CJK}
\usepackage{xcolor}
\usepackage{textcomp}
\usepackage{listings}
\usepackage{amsfonts}
\usepackage{amsmath}
\usepackage{amssymb}
\usepackage{amsthm}
\usepackage[colorlinks, linkcolor=blue, anchorcolor=blue, citecolor=blue]{hyperref}
\usepackage{scalerel}
\usepackage{url}
\usepackage{indentfirst}
\usepackage{authblk}

\usepackage[sort&compress]{natbib}

\numberwithin{equation}{section}

\theoremstyle{plain}
\newtheorem{theorem}{Theorem}[section]

\newtheorem{proposition}{Proposition}[section]

\newtheorem{lemma}{Lemma}[section]

\newtheorem{corollary}{Corollary}[section]

\theoremstyle{definition}
\newtheorem{definition}{Definition}[section]

\newtheorem{example}{Example}[section]

\theoremstyle{remark}
\newtheorem{remark}{Remark}[section]

\newcommand{\modT}{\hspace{-0.3em}\mod T}
\newcommand{\pian}[1]{\frac{\partial}{\partial #1}}
\newcommand{\Pian}[1]{\dfrac{\partial}{\partial #1}}
\newcommand{\RN}[1]{%
  \textup{\uppercase\expandafter{\romannumeral#1}}%
}

\title{Entropy Production and Circulations of Time-periodic Diffusion Processes on Compact Manifolds
\thanks{D.-Q. J. acknowledges support from National Natural Science Foundation of China with grant No. 12090015 and grant No. 12093157012.}}
\author{
  Da-Quan~Jiang\thanks{LMAM, School of Mathematical Sciences, Peking University, Beijing, China. Center for Statistical Science,
Peking University, Beijing, China. E-mail: \texttt{jiangdq@math.pku.edu.cn}}
  \qquad
  Weijian~Sun\thanks{School of Mathematical Sciences, Peking University, Beijing, China. E-mail: \texttt{sunweijian@pku.edu.cn}}
}

\begin{document}
\maketitle

\begin{abstract}
    In this study we investigate the reversibility and entropy production of diffusion processes with smooth time-periodic coefficients on compact manifolds. 
    We establish necessary and sufficient conditions for periodic reversibility. We derive the strong law of large numbers for sample entropy production rate 
    and sample rotation numbers, and identify their respective limits explicitly. Finally, we prove the circulation decomposition formula, 
    which states that the entropy production rate of the process decomposes into a linear sum of three contribution terms: circulation, hidden circulation and a term quantifying temporal inhomogeneity.
\end{abstract}
\textbf{MSC2020 subject classifications:} 60J60, 58J65, 60H10, 60F15.

\section{Introduction}

At thermodynamic equilibrium, a system satisfies microscopic reversibility and detailed balance, and there is no sustained macroscopic probability current in the long-time regime. 
But when the system is continuously driven by external energy input, applied forces, or chemical potential differences, it can be maintained away from equilibrium. 
In nonequilibrium states, persistent probability currents may arise, reflecting a directional asymmetry between the forward and time-reversed dynamics. 
These currents provide a natural dynamical signature of nonequilibrium behavior and underlie many transport and conversion processes in physical and biological systems \cite{Hill19661,Hill19662,Hill1977,Sch1976}.

Entropy production provides a quantitative characterization of this irreversibility. 
In stochastic descriptions, it can be understood through the asymmetry between the probabilities of a trajectory and its time-reversed counterpart. 
This perspective connects entropy production directly with the physical notion of irreversibility and provides a probabilistic formulation of the second law of thermodynamics. 
For Markov processes, entropy production and its relation to circulation have been studied extensively, beginning with the cycle and circulation descriptions of Markov chains \cite{QQQ,QQ1,Sch1976}. 
For more general Markov processes, entropy production can likewise be formulated in terms of the relative entropy between the forward process and its time reversal \cite{QQ2}. 
Thus, irreversibility can be described pathwise, while entropy production and its statistics quantify the resulting asymmetry between the forward and time-reversed path measures.

A related feature of nonequilibrium dynamics is the presence of persistent circulation. 
Rather than merely describing instantaneous transitions between states, circulation captures the net transport accumulated along closed cycles in state space. 
In discrete-state systems, this viewpoint is closely related to cycle decompositions of nonequilibrium currents and to the circulation structure of chemical reaction networks \cite{Hill1975,Sch1976,QQQ}. 
Such cycles may represent persistent transport of particles, chemical species, or energy, and therefore provide a natural connection between the probabilistic description of a stochastic process and the physical mechanisms of nonequilibrium transport. 
Especially, in spatially or configurationally periodic systems, these cyclic currents may further give rise to directed transport, as in molecular and Brownian motors \cite{JAP1997,Ast1997}. 
For diffusion processes on manifolds, circulation provides a geometric counterpart of this picture: stochastic trajectories may exhibit persistent winding along nontrivial topological directions of the state space, 
so that circulation measures a generalized form of transport around the manifold \cite{M,QW}.

Nonequilibrium phenomena are not restricted to systems maintained under a constant external drive. 
Many physical and biological systems are subject to time-dependent or periodic forcing. 
Examples include Brownian motors, molecular motors, and systems exhibiting stochastic resonance, where periodic forcing interacts with thermal fluctuations to produce directed transport or enhanced responses \cite{Ast1997,Rei2002,JAP1997,Ben}. 
In such systems, the external driving prevents the dynamics from settling into an equilibrium state, while its periodicity can lead, after transients have decayed, to a statistical regime that is itself periodic in time. 
The resulting dynamics is therefore intrinsically time-dependent: although the probability distribution does not become stationary, it may return to itself after each driving period. 
For Markov processes, such distribution is called periodic invariant distribution in \cite{FZ2020}, and the existence and uniqueness of such distribution have been proven for a variety of Markov processes \cite{GJQ,BCFG2018,HLT2016}.

These physical considerations motivate the mathematical problem studied in this paper. 
We consider a time-periodic diffusion process $X=\{X_t:t\ge 0\}$ on a $d$-dimensional orientable compact Riemannian manifold $M$ with smooth coefficients $A$ and $b$. 
Mathematically, the process is defined as the Markov process with infinitesimal generator 
\begin{equation}\label{eq:infgen}
    \mathcal{A}_t=\dfrac{1}{2}A_t\nabla^2+b_t,
\end{equation}
where the diffusion coefficient $A_t$ is a smooth, positive definite (1,1)-tensor, the drift coefficient $b_t$ is a smooth vector field, 
and both are time-periodic with period $T>0$. 
Our aim is to investigate reversibility and entropy production in the long-time periodic regime and to understand how temporal inhomogeneity affects their relationship with circulation. 
In particular, we seek to extend the stationary circulation decomposition to time-periodic diffusion processes, taking into account the additional contribution arising from periodic driving.

Entropy production is also closely connected with fluctuation theory and large-deviation descriptions of nonequilibrium dynamics \cite{GC1995,LS1999}. These connections provide a broader and refined probabilistic framework for nonequilibrium fluctuations. 
However, they are not the focus of the present work, and will be addressed in future works.

The organization of this paper is as follows. 
In \autoref{sec:ergodic}, we show the existence and uniqueness of periodic invariant distribution of the process and derive some results on ergodicity. For homogeneous diffusion processes, there are many powerful results for the uniqueness of invariant measure 
\cite{MT1993,AK1987,MSH2002,MH2006,Has2011}, and for time-periodic drift in Euclidean space \cite{HLT2016}.
Feng et al. \cite{FZZ} studied the exponential ergodicity for time-periodic diffusions on Euclidean spaces. 
We extend these results to compact manifolds and present an ergodic theorem based on the existence and uniqueness of periodic invariant measures.

In \autoref{sec:reverse}, we study the reverse process and reversibility for time-periodic diffusion processes. 
While Jiang, Qian and Qian \cite[Chapter 5]{JQQ} studied the reverse process of homogeneous diffusion processes on compact manifolds, 
we extend these results to non-homogeneous cases. Ge et al. \cite{GJQ} studied Markov chains with time-periodic transition probability. 
They defined periodic reversibility for a time index and complete periodic reversibility while demonstrating their non-equivalence. 
Similarly, in our diffusion model, we find that these reversibility types are non-equivalent; however, unlike discrete-time cases, complete periodic reversibility implies homogeneity.

In \autoref{sec:entropy}, we consider the entropy production. 
The \emph{sample entropy production} over the time interval $[s,t]$ is defined as the logarithm of the Radon-Nikodym derivative of the distribution of the forward process $\left(\mathbb{P}_{[s,t]}\right)$ 
with respect to the distribution of the reverse process $\left(\mathbb{P}^{-}_{[s,t]}\right)$ \cite{QQ2}: 
\begin{equation}
    \label{defep}
    e_p(s,t,\omega)=\ln\dfrac{d\mathbb{P}_{[s,t]}}{d\mathbb{P}^{-}_{[s,t]}}(\omega).
\end{equation}
Qian and Wang \cite{QW} proved the law of large numbers for sample entropy production of homogeneous diffusion processes on compact manifolds. 
Qian and Zhang \cite{QZ2011} proved the law of large numbers for the sample entropy production of coupled diffusions.
We prove the almost sure convergence of sample entropy production rate for time-periodic diffusion processes and derive its explicit expression of the limit.

In \autoref{sec:circdecomposition}, we extend the circulation decomposition for homogeneous diffusion process on manifold to time-periodic cases. 
For Markov chains, entropy production rate can be decomposed into the sum of terms related to the circulation of the cycles \cite{QQ1}. 
For diffusion processes on compact manifolds, rotation numbers provide a natural analogue of the cycle circulations of Markov chains, characterizing the long-time oriented motion of trajectories around nontrivial topological cycles. 
Qian and Wang \cite{QW} proved that for homogeneous diffusion processes, the entropy production rate can be decomposed into two parts: one is the sum of circulations around the homological holes, the other is called hidden rotation. 
We prove an analogous decomposition for time-periodic diffusion processes with an additional term capturing time inhomogeneity. 
Although invariant measures are generally not explicitly computable, we discuss in \autoref{sec:mainexample} a case where all quantities analyzed herein become computable.

\section{Ergodicity}\label{sec:ergodic}
In this section, we present the existence and uniqueness of periodic invariant distribution and the ergodic theorems for time-periodic processes. 
Unlike time-homogeneous cases, general time-dependent processes do not necessarily admit invariant measures. 
As a substitute, we employ the periodic invariant measure concept introduced by Feng and Zhao \cite{FZ2020}: 

\begin{definition}[Feng and Zhao \cite{FZ2020}]
    Denote $\{\mathcal{P}_{s,t}\}$ the transition operator from time $s$ to time $t$. 
    A family of probability measures $\{\mu_t\}$ is called \emph{periodic invariant measure} if 
    $$\mu_{t+T}=\mu_{t}\quad \forall t\in \mathbb{R_+},\qquad \mu_t=\mathcal{P}_{s,t}\mu_s \quad\ \forall 0<s<t.$$
\end{definition}


Feng et al. \cite{FZZ} studied exponential ergodicity for time-periodic diffusions on Euclidean spaces. We extend these results to diffusion processes on compact manifolds: 

\begin{theorem}
    \label{expconvergence}
    There exists a unique periodic invariant distribution $\{\rho_s\}$ with positive density $\rho_s(x)$ smooth on $\mathbb{R}_{+}\times M$ with respect to the Riemannian volume $dx$. 
    Moreover, if the process starting at time $s$ has an initial distribution with smooth positive density $\mu_s(x)$, then the density at time $u$, denoted $\mu_u(x)$, has uniform bound $[c_0,C_0]$ 
    for all $x\in M$ and $u>s$ with $0<c_0<C_0<\infty$.
    Furthermore, there exist constants $C_1,\varepsilon>0$ such that $$|\mu_u-\rho_u|,|\nabla(\ln\mu_u)-\nabla(\ln\rho_u)|\le C_1e^{-\varepsilon(u-s)}$$ for all $x\in M$ and $u>s$.
\end{theorem}


\begin{proof}
\cite[Lemma 3.1]{FZZ} showed that periodic invariant distributions can be matched with invariant distributions of the one-step Markov transition kernel $\mathcal{P}_{0,T}$. 
For diffusion processes on compact manifolds, it is known that 
the process has a smooth and positive transition probability density $p(s,t,x,y)$. 
So $\mathcal{P}_{0,T}$ satisfies Doeblin's condition, which implies the existence of 
a unique invariant probability distribution $\rho_0$ for $\mathcal{P}_{0,T}$ with a smooth positive probability density $\rho_0(x)$. 
Defining $\rho_t=\mathcal{P}_{0,t}\rho_0$ for all $t>0$, the family $\{\rho_t\}$ is the unique periodic invariant distribution, and each $\rho_t$ 
has a positive density $\rho_t(x)$ smooth on $\mathbb{R}_{+}\times M$.

Now we prove the exponential convergence. 
For $t>s$, let $n$ be the unique integer such that $nT<t-s\le (n+1)T$. For arbitrary initial distributions 
$\mu_0$ and $\nu_0$, let $\mu_t$ and $\nu_t$ denote the distribution of $X_t$ at time $t$, respectively.
Then $\mu_t$ and $\nu_t$ satisfies: 
\begin{equation*}
    \begin{aligned}
        d_{TV}(\mu_t,\nu_t)&=\frac{1}{2}\int_M|\mu_t-\nu_t|(dy)\\
        &=\frac{1}{2}\int_M\left|\int_M p_{s+nT,t}(x,y)(\mu_{s+nT}(dx)-\nu_{s+nT}(dx))\right|dy\\
        &\le \frac{1}{2}\int_M\int_M p_{s+nT,t}(x,y)|\mu_{s+nT}-\nu_{s+nT}|(dx)dy\\
        &=\frac{1}{2}(2d_{TV}(\mu_{s+nT},\nu_{s+nT}))=d_{TV}(\mu_{s+nT},\nu_{s+nT}),
    \end{aligned}
\end{equation*}
where $d_{TV}$ means the total variation distance.

Notice that $\mathcal{P}_{s,s+nT}=\mathcal{P}_{s+(n-1)T,s+nT}\cdots\mathcal{P}_{s,s+T}=\mathcal{P}_{s,s+T}^n$, 
and $\mathcal{P}_{s,s+T}$ contracts under the total variation distance for probability measures: 
For arbitrary probability distributions $\alpha$ and $\beta$, 
\begin{equation*}
    \begin{aligned}
        d_{TV}(\mathcal{P}_{s,s+T}\alpha,\mathcal{P}_{s,s+T}\beta)&=\frac{1}{2}\int_M \left|\int_M p_{s,s+T}(x,y)(\alpha(dx)-\beta(dx))\right|dy\\
        &=\frac{1}{2}\int_M \left|\int_M (p_{s,s+T}(x,y)-\delta)(\alpha(dx)-\beta(dx))\right|dy\\
        &\leq \frac{1}{2}\int_M \int_M (p_{s,s+T}(x,y)-\delta)|\alpha-\beta|(dx)dy\\
        &=\frac{1}{2} (1-\delta V(M))\int_M |\alpha-\beta|(dx)\\
        &=(1-\delta V(M))d_{TV}(\alpha,\beta)
    \end{aligned}
\end{equation*}
where $\delta=\min\limits_{\substack{x,y\in M\\v\in[s,s+T]}}p_{v,v+T}(x,y)>0$ and $V(M)$ is the Riemannian volume of the manifold $M$. 
    Therefore, 
\begin{equation*}
    \begin{aligned}
        d_{TV}(\mu_u,\rho_u)&\le d_{TV}(\mu_{s+nT},\rho_{s+nT})\\
        &\le (1-\delta V(M))^n d_{TV}(\mu_{s},\rho_{s})\\
        &\le e^{-\varepsilon(u-s-T)}
    \end{aligned}
\end{equation*}
    for some $\varepsilon>0$. 

    Now we are ready to prove the exponential convergence of $\mu_u$ and $\nabla\mu_u$. 
    For $u>s+T$ and $x\in M$, we have: 
        \begin{equation*}
            \begin{aligned}
                &|\mu_u(x)-\rho_u(x)|=\left|\int_M p(u-T,u,y,x)(\mu_{u-T}(y)-\rho_{u-T}(y))dy\right|\\
                \le& \max\limits_{x,y\in M}p(u-T,u,y,x)\cdot\int_M \left|\mu_{u-T}(y)-\rho_{u-T}(y)\right|dy\\
                \le& \max\limits_{\substack{x,y\in M\\v\in[s,s+T]}}p(v,v+T,y,x)\cdot 2e^{-\varepsilon (u-T-s-T)}\\
                \le& C_1e^{-\varepsilon (u-s)},
            \end{aligned}
        \end{equation*}
        and 
        \begin{equation*}
            \begin{aligned}
                &|\nabla \mu_u(x)-\nabla \rho_u(x)|=\left|\int_M \nabla_x p(u-T,u,y,x)(\mu_{u-T}(y)-\rho_{u-T}(y))dy\right|\\
                \le& \max\limits_{\substack{x,y\in M\\v\in[s,s+T]}}|\nabla_x p(v,v+T,y,x)|\cdot\int_M \left|\mu_{u-T}(y)-\rho_{u-T}(y)\right|dy\le C_2e^{-\varepsilon (u-s)}.
            \end{aligned}
        \end{equation*}
        For $u\in[s,s+T]$, the smoothness of $\mu$ and $\rho$ gives a boundary, so we can find constants $C'_1$ and $C'_2$ such that the inequality holds for all $u\ge s$.

        To estimate $\left|\nabla(\ln\mu_u)-\nabla(\ln\rho_u)\right|$, we require upper and lower bounds for $\mu_u$. 
        Define $g_u(x)=\dfrac{\mu_u(x)}{\rho_u(x)}$. Then $g_u(x)$ satisfies:
        \begin{equation*}
            \begin{cases}
                \dfrac{d}{du}g_u=\dfrac{1}{2}\nabla\cdot(A_u\nabla g_u)+\dfrac{1}{\rho_u}\left<A_u\nabla\rho_u-\rho_u\hat{b}_u,\nabla g_u\right>\quad u>s\\
                \hspace{1.5em} g_s=\dfrac{\mu_s}{\rho_s}
            \end{cases}
        \end{equation*}

        By maximal and minimal principles, $g_u(x)\in\left[\min\limits_{y\in M}g_s(y),\max\limits_{y\in M}g_s(y)\right]$ for all $x\in M$. Let 
        $c_0=\min\limits_{\substack{u\in[s,s+T]\\x\in M}}\rho_u(x)\min\limits_{x\in M}\dfrac{\mu_s(x)}{\rho_s(x)}$,\ $C_0=\max\limits_{\substack{u\in[s,s+T]\\x\in M}}\rho_u(x)\max\limits_{x\in M}\dfrac{\mu_s(x)}{\rho_s(x)}$, 
        then $0<c_0<C_0<\infty$, and $\mu_u(x)=\rho_u(x)g_u(x)\in[c_0,C_0]$ for all $u\ge s$ and $x\in M$.

        Therefore, for $u\ge s$, 
        \begin{equation*}
            \begin{aligned}
                &\left|\nabla(\ln\mu_u)-\nabla(\ln\rho_u)\right|=\left|\dfrac{1}{\mu_u}\nabla\mu_u-\dfrac{1}{\rho_u}\nabla\rho_u\right|\\
                \le& \dfrac{1}{\mu_u}|\nabla\rho_u-\nabla\mu_u|+\dfrac{|\nabla\rho_u|}{\mu_u\rho_u}|\mu_u-\rho_u|\\
                \le& C_3C'_2e^{-\varepsilon(u-s)}+C_4C'_1e^{-\varepsilon(u-s)}\\
                =& C_5e^{-\varepsilon(u-s)}.
            \end{aligned}
        \end{equation*}
\end{proof}

Now we introduce the SDE expression of the diffusion process. 
According to Hsu \cite{Hsu}, analogous to the Euclidean space, the diffusion process is the solution process to the 
stochastic differential equation on the manifold $M$
\begin{equation}\label{mainstrSDE}
    dX_t=\sum\limits_{i=1}^{D}V^i_t(X_t)dB_t^i+b_t(X_t)dt,
\end{equation}
where $B_t=(B_t^1,\cdots,B_t^D)$ is a $D$-dimensional Brownian motion independent of $X_0$, $V_t^i,\ i=1,\cdots,D$ are smooth vector fields with time period $T$ such that 
$A_t(X)=\sum\limits_{i=1}^{D}\left<V_t^i,X\right>V_t^i$ for every $X\in TM$, and for $D$ large enough, the vector fields $V_t^i$ can be found. 
Moreover, the SDE admits a unique strong solution, exhibits no explosion, and satisfies the It\^{o} formula.

To establish the ergodic theorem for the time-periodic process, we embed the time coefficient into the state space and utilize the ergodic properties of the lifted process. 
Consider the space-time manifold $\hat{M}=M\times \mathbb{R}/T\mathbb{Z}=M\times \mathbb{S}$ and the lifted process 
$\hat{X}_t=(X_t,a_t),\ a_t=t\modT$. Then the process $\hat{X}_t$ satisfies the SDE: 
\begin{equation}\label{eq:spacetime}
    dY_t=\sum\limits_{i=1}^{D}W^i(Y_t)dB^i_t+W^0(Y_t)dt,
\end{equation}
where $W^i(x,u\modT)=V^i_u(x)$, $i=1,\cdots,D$, and $W^0(x,u\modT)=b_u(x)+\pian{a}$ are well-defined smooth vector fields on $\hat{M}$. Then 
(\ref{eq:spacetime}) produces a one-parameter Markov semigroup $\hat{\mathcal{P}}_t$. 
We now prove the following: 

\begin{lemma}\label{thm:extunique}
    $\hat{\rho}=\frac{1}{T}\int_{[0,T)}\rho_t\otimes\delta_{t\modT}dt$ is the unique invariant distribution of the Markov process $\{\hat{X}_t\}.$
\end{lemma}

It is straightforward to verify that $\hat{\rho}$ is an invariant distribution: For every $s$, 
$$\hat{\mathcal{P}}_s\hat{\rho}=\frac{1}{T}\int_{[0,T)}\mathcal{P}_{t,t+s}\rho_t\otimes\delta_{(t+s)\modT}dt=\dfrac{1}{T}\int_{[0,T)}\rho_{s+t}\otimes\delta_{(t+s)\modT}dt=\hat{\rho}.$$

First we prove the uniqueness. Suppose $\hat{\nu}$ is an invariant distribution of $\hat{\mathcal{P}}_t$. Let $X_0\sim \hat{\nu}$ be independent of the driving process of the SDE (\ref{eq:spacetime}). 
Then for every $t>0$, we have $X_t\sim \hat{\nu}$, and therefore $X_r\sim \hat{\nu}$, where $r\sim U[T,2T)$ is independent of $\{X_t\}$. 
Now consider $X_r$. The conditional distribution of $a(X_r)$ given $X_0$ is uniform on $\mathbb{S}$ for every possible value of $X_0$, so the time-wise marginal distribution of $\hat{\nu}$ must be $U(\mathbb{S})$.
Furthermore, for any $a\in\mathbb{S}$, when $X_0=(x,b)$, the time coefficient of $X_r$ equals to $a$ if and only if $r=a-b\modT$, 
thus the distribution of $X_{T+(a-a(X_0))\modT}$ (denoted by $\nu_a$) must coincide with the conditional distribution of $\hat{\rho}$ on $M$ given time coefficient $a$. For convenience, we define $\nu_t=\nu_{t\modT}$ for all $t>0$.

However, the conditional distribution is uniquely defined almost everywhere, but not everywhere on $\mathbb{S}$, so we need to establish a continuity property of the family $\{\nu_t\}$ to utilize the uniqueness of invariant distribution, and 
then derive the uniqueness.
\begin{lemma}\label{UCunderTV}
    $\{\nu_t\}$ must be uniformly continuous under the total variation distance $d_{TV}$.
\end{lemma}
\begin{proof}
From the definition of $\nu_t$, we have for $t>2T$, $\nu_t=\frac{1}{T}\int_{t-2T}^{t-T}\mathcal{P}_{s,t}\nu_s ds$.
Then for $t_1$, $t_2$ satisfying $3T<t_1,t_2<5T, 0<\varepsilon<T/3, 0<t_2-t_1<\varepsilon,$
\begin{equation*}
    \begin{aligned}
        d_{TV}(\nu_{t_1},\nu_{t_2})&=d_{TV}\left(\frac{1}{T}\int_{t_2-2T}^{t_1-T}\mathcal{P}_{s,t_1}\nu_s ds+\frac{1}{T}\int_{t_1-2T}^{t_2-2T}\mathcal{P}_{s,t_1}\nu_s ds,\right.\\
        &\hspace{3.75em}\left.\frac{1}{T}\int_{t_2-2T}^{t_1-T}\mathcal{P}_{s,t_2}\nu_s ds+\frac{1}{T}\int_{t_1-T}^{t_2-T}\mathcal{P}_{s,t_2}\nu_s ds\right)\\
        &\le \sup\limits_A \frac{1}{T}\left|\int_{t_2-2T}^{t_1-T}(\mathcal{P}_{s,t_1}\nu_s-\mathcal{P}_{s,t_2}\nu_s)(A) ds\right|+\frac{1}{T}(t_2-t_1)+\frac{1}{T}(t_2-t_1)\\
        &\le \frac{1}{T}V(M)\max\limits_{\substack{t_2-2T\le s\le t_1-T\\x,y\in M}}|p_{s,t_1}(x,y)-p_{s,t_2}(x,y)|+\frac{2}{T}\varepsilon\\
        &\le \left(\frac{1}{T}V(M)\max\limits_{i=0,\cdots,4}\max\limits_{\substack{s\in[(1+i/3)T,(2+(2+i)/3)T]\\t\in[(3+i/3)T,(3+(2+i)/3)T]\\x,y\in M}}|\partial_t p_{s,t}(x,y)|+\frac{2}{T}\right)\varepsilon\\
        &=C\varepsilon,
    \end{aligned}
\end{equation*}
where the last inequality holds because there exists $i\in\{0,\cdots,4\}$ such that $[t_1,t_2]\in[(3+i/3)T,(3+(2+i)/3)T]$. 
Together with the periodicity of $\nu_t$, the uniform continuity of $\nu_t$ is ensured.
\end{proof}

We now complete the proof of \autoref{thm:extunique}. 
Returning to the process $\{X_t\}$, notice that $a(X_t)=a(X_0)+t$, we have the conditional distribution of $X_t$ given $a(X_t)=t$ must be $\nu_t$ for every $t>0$. Since $a(X_t)=t$ if and only if $a(X_0)=0$, 
$\nu_t=\mathcal{P}_{0,t}\nu_0$ for almost every $t>0$.
Using the same technique as in proving \autoref{UCunderTV}, we observe that $\mathcal{P}_{0,t}\nu_0$ is also continuous on $T/2\le t\le 2T$. 
Therefore, $\nu_t=\mathcal{P}_{0,t}\nu_0$ for all $T/2\le t\le 3T$. At $t=T$, $\nu_0=\nu_T=\mathcal{P}_{0,T}\nu_0$. 
Hence $\nu_0=\rho_0, \nu_t=\rho_t,\ T/2\le t\le 2T$, and by periodicity, $\nu_t=\rho_t$ for every $t\ge 0$, thus 
$\hat{\nu}=\frac{1}{T}\int_{[0,T)}\rho_t\otimes\delta_{t\modT}dt=\hat{\rho}.$


We consider $\{Y_t\}$ satisfying (\ref{eq:spacetime}) with initial distribution $\hat{\rho}$. Then $Y$ is a stationary Markov process. 
To state the ergodic theorem, we introduce some notations: $\Omega=C(\mathbb{R}_{\ge 0},\hat{M})$ the set of continuous paths, 
$\mathcal{F}_{s,t}=\sigma(Y_u:s\le u\le t),\ 0\le s\le t<+\infty$, $\mathcal{F}=\mathcal{F}_{0,+\infty}$. For any path $\omega\in\Omega$ and $s>0$, 
define $\theta_s(\omega)(t)=\omega(s+t)$ for all $t\ge 0$, which is a measurable map from $(\mathbb{R}_{\ge 0}\times \Omega,\mathcal{B}(\mathbb{R}_{\ge 0})\times \mathcal{F})$
to $(\Omega,\mathcal{F})$.


We state the following ergodic lemma, which is an immediate consequence of the continuous-time ergodic theorem \cite[Theorem 9.8]{Kallenberg2021} and 
the structure theorem of the $\sigma$-field of invariant subsets, which is stated in \cite[Remark 3.9]{Bellet2006} (see the proof of \cite[Theorem 3.8]{Bellet2006}):
\begin{lemma}\label{liftedergodic}
    For every $f\in L^1(\Omega,\mathcal{F})$, 
    \begin{equation}
        \lim\limits_{t\to +\infty}\frac{1}{t}\int_{0}^{t}f(\theta_s(\omega))ds=E(f|\mathcal{J}_{\hat{\rho}})\quad a.s.\ and\ in\ L^1,
    \end{equation}
    where $\mathcal{J}_{\hat{\rho}}=\{\{\omega_0\in A\}:A\in\mathcal{I}_{\hat{\rho}}\}$, $\mathcal{I}_{\hat{\rho}}$ denotes the $\hat{\rho}$-almost invariant $\sigma$-field
    defined by $\{A\in\mathcal{B}(\hat{M}):\hat{\mathcal{P}}_s(x,A)=1\quad \hat{\rho}\text{-}a.s.\ x\in A,\ \forall s>0\}$.
\end{lemma}

For diffusion processes on manifolds, the invariant distribution is unique, so the process is ergodic, so the almost-invariant $\sigma$-field is trivial under the invariant distribution $\hat{\rho}$,
so we have $E(f|I_{\hat{\rho}})=Ef$.

We now return to the process $\{X_t\}$ and state the following ergodic theorem:
\begin{corollary}
    \label{ergodic1}
    For every initial distribution $\nu_0$ on $M$ and every bounded function $f$ 
    measurable with respect to $(\Omega,\mathcal{F})$, 
    \begin{equation}
        \lim\limits_{t\to +\infty}\frac{1}{t}\int_{0}^{t}f((X_{s+\cdot},(s+\cdot)\modT))ds=\mathbb{E}_{\hat{\rho}}f\quad \mathbb{P}_{\nu_0\times\delta_0}\text{-}a.s.,
    \end{equation}
    where $\mathbb{P}_{\nu}$ denotes the distribution of the process $\{\hat{X}_t\}$ with initial distribution $\nu$ on $M\times\mathbb{S}$, and $\mathbb{E}_{\nu}$ denotes the corresponding expectation.
\end{corollary}

\begin{proof}[Proof of \autoref{ergodic1}]
    The distinction between \autoref{ergodic1} and \autoref{liftedergodic} lies in the initial distribution: 
    In \autoref{liftedergodic}, the initial distribution is $\hat{\rho}$, but for the process $\{\hat{X}_t\}$, the initial value satisfies $a(\hat{X}_0)=0$, 
    so the focus is on the initial distribution.

For each $x\in M$, define 
$$q_{x,u}=1-\mathbb{P}_{\delta_x\times\delta_u}\left(\lim\limits_{t\to +\infty}\frac{1}{t}\int_{0}^{t}f((X_{s+\cdot},(s+\cdot)\modT))ds=\mathbb{E}_{\hat{\rho}}f\right).$$

By Fubini's theorem, for every $u\le 2T$, $$\int_{0}^{u}f((X_{s+\cdot},(s+\cdot)\modT))ds$$ exists and is almost surely finite. 
So $$\mathbb{P}_{\delta_x\times\delta_0}\left(\lim\limits_{t\to +\infty}\frac{1}{t}\int_{0}^{t}f((X_{s+\cdot},(s+\cdot)\modT))ds=\mathbb{E}_{\hat{\rho}}f\right)$$ equals to 
$$\mathbb{P}_{\delta_x\times\delta_0}\left(\lim\limits_{t\to +\infty}\frac{1}{t}\int_{0}^{t-u}f((X_{u+s+\cdot},(u+s+\cdot)\modT))ds=\mathbb{E}_{\hat{\rho}}f\right).$$ 

Note that the process $(X_{u+\cdot},(u+\cdot)\modT)$ 
has initial distribution $(\mathcal{P}_{0,u}\delta_{x})\otimes \delta_{u\modT}$. 
Thus $$q_{x,0}=\int_M q_{y,u}\cdot(\mathcal{P}_{0,u}(\delta_x))(dy).$$

Therefore, 
\begin{equation*}
    \begin{aligned}
        q_{x,0}&=\frac{1}{T}\int_{M\times [T,2T]} q_{y,u}(\mathcal{P}_{0,u}(\delta_x))(dy)du\\
        &=\int_{M\times \mathbb{S}}q_{y,u}p_{0,u+T}(x,y)dydu.
    \end{aligned}
\end{equation*}

However, by \autoref{liftedergodic}, $\int_{M\times \mathbb{S}}q_{y,u}d\hat{\rho}=0$. But $\hat{\rho}$ also has smooth density $\dfrac{1}{T}\rho_u(y)>0$. 
So there exists a constant $C\in(0,+\infty)$ such that $p_{0,u+T}(x,y)\le \dfrac{C}{T}\rho_u(y)$ for every $u\in [0,T],\ x,y\in M$. So $q_{x,0}\le C\int_{M\times \mathbb{S}}q_{y,u}d\hat{\rho}=0$ for every $x\in M$, 
hence for initial distribution $\nu_{0}\otimes \delta_{0}$, the probability that the equality does not hold is $\int_M q_{x,0}\nu_0(dx)=0$, which proves the almost sure convergence.
\end{proof}

When $f((X_{s+\cdot},(s+\cdot)\modT))$ depends only on $s$ and $X_s$, we derive the following ergodic theorem for periodic functions, which will be used frequently in following parts of the article: 
\begin{corollary}{(Ergodic Theorem for Periodic Functions)}
    \label{ergodic}
    For all initial distribution $\nu_0$ on $M$ and 
    bounded measurable function $f$ on $M\times\mathbb{R}_{>0}$ satisfying $f(x,s+T)=f(x,s)$, 
    \begin{equation}
        \lim\limits_{t\to +\infty}\frac{1}{t}\int_{0}^{t}f(X_s,s)ds=\dfrac{1}{T}\int_{0}^{T}\int_M f(x,s)\rho_s(x)dxds\quad \mathbb{P}_{\nu_0\times\delta_0}\text{-}a.s..
    \end{equation}
\end{corollary}

\section{Reverse Process and Reversibility}\label{sec:reverse}
The reverse process of homogeneous diffusion processes on compact manifold has been 
studied in \cite[Chapter 5]{IW1981}. Here we extend the results to non-homogeneous case.

For the subsequent analysis, we assume the diffusion process has a smooth initial probability density function $\mu_0$ with respect to the Lebesgue measure on $M$. 
Then by the smoothness of transition probability density $p(s,t,x,y)$, the probability density at time $u$, given by $\mu_u(x)=\int_M p(0,u,y,x)\mu_0(y)dy$, is smooth on $\mathbb{R}_{>0}\times M$. 



    \begin{theorem}
        \label{reverseprocess}
        Consider a diffusion process with smooth density $\mu_s(x)$ at time $s$. Over the time interval $[s,t]$, the reverse process is 
        a diffusion process with initial distribution $\mu_t(x)dx$, diffusion tensor of $\mathbf{A}_{s+t-u}$, and drift vector field 
        $b^{-}_{u}=-b_{s+t-u}+A_{s+t-u}(\nabla(\ln\mu_{s+t-u}))+\nabla \mathbf{A}_{s+t-u}$, where $\mu_t(x)=\int_M p(s,t,y,x)\mu_s(y)dy$ denotes 
        the distribution density of the diffusion process of the forward process at time $t$.
    \end{theorem}

    To prove \autoref{reverseprocess}, we first show that the reverse process is Markovian:
    \begin{lemma}
        The reverse process over $[s,t]$ satisfies the Markov property, has initial distribution $\mu_t(x)dx$, and has transition density given by 
        \begin{equation}
            p^{-}(u_1,u_2,x,y)=p(s+t-u_2,s+t-u_1,y,x)\dfrac{\mu_{s+t-u_2}(y)}{\mu_{s+t-u_1}(x)}.
        \end{equation}
    \end{lemma}
    \begin{proof}
        Let $\mathbb{P}_{[s,t]}^{-}$ denote the distribution of the reverse process over the time interval $[s,t]$. For $n\ge 1$, $s=u_0<u_1<\cdots<u_n=t$, $f\in \mathcal{C}_b(M^{n+1})$, we have: 
        \begin{equation*}
            \begin{aligned}
                &\mathbb{E}^{\mathbb{P}_{[s,t]}^-}f(X_{u_0},\cdots,X_{u_n})=\mathbb{E}^{\mathbb{P}_{[s,t]}^+}f(X_{s+t-u_0},\cdots,X_{s+t-u_n})\\
                =&\int_{M^{n+1}} f(x_0,\cdots,x_{n})\mu_s(x_n)\prod_{i=0}^{n-1}p(s+t-u_{i+1},s+t-u_{i},x_{i+1},x_{i})dx_0\cdots dx_n\\
                =&\int_{M^{n+1}} f(x_0,\cdots,x_{n})\mu_t(x_0)\prod_{i=0}^{n-1}\left(p(s+t-u_{i+1},s+t-u_{i},x_{i+1},x_{i})\dfrac{\mu_{s+t-u_{i+1}}(x_{i+1})}{\mu_{s+t-u_{i}}(x_{i})}\right)\\
                &\hspace{3em}dx_0\cdots dx_n\\
                =&\int_{M^{n+1}} f(x_0,\cdots,x_{n})\mu_t(x_0)\prod_{i=0}^{n-1}p^{-}(u_i,u_{i+1},x_{n-i-1},x_{n-i})dx_0\cdots dx_n,
            \end{aligned}
        \end{equation*}
        so the reverse process has initial distribution $\mu_t(x)dx$, satisfies Markov property, and has a smooth probability density $p^{-}$.
    \end{proof}

    Note that the transition probability density $p(s,t,x,y)$ satisfies the Fokker-Planck equation: 
    \begin{equation}
        \dfrac{\partial}{\partial t}p(s,t,x,y)=(\mathcal{A}_t)_y^{*} p,
    \end{equation}
    where $^*$ denotes the conjugate with respect to the Lebesgue measure here and below, and the Kolmogorov backward equation: 
    \begin{equation}
        \dfrac{\partial}{\partial s}p(s,t,x,y)=-(\mathcal{A}_s)_x p.
    \end{equation}
    Then $p(s,t,x,y)$ is smooth on $\{s<t\}$, and the distribution of the forward process at time $u$ has 
    density $\mu_u(x)=\int_M p(s,u,y,x)\mu_s(y)dy$ smooth on $[s,+\infty)\times M$. Then we derive the generator of the reverse process from the generator of the original process.

    \begin{lemma}
        The generator of the reverse process acts on $C^{\infty}(M)$ as 
        \begin{equation}
            \mathcal{A}^{-}_{u}g=\dfrac{1}{\mu_{u'}}\left(\mathcal{A}_{u'}^{*} (g\mu_{u'})-g\mathcal{A}_{u'}^{*}\mu_{u'}\right),
        \end{equation}
        where $u'=s+t-u$.
    \end{lemma}
    \begin{proof}
        For every $f,g\in C^{\infty}(M)$,$s\le u_1<u_2< t$, 
        \begin{equation*}
            \begin{aligned}
                 &\int_{M^2}f(y)\mu_{s+t-u_1}(y)p^{-}(u_1,u_2,y,x)(\mathcal{A}^{-}_{u_2})_{x}g(x)dxdy\\
                =&\dfrac{\partial}{\partial u_2}\mathbb{E}^{\mathbb{P}_{[s,t]}^-}f(X_{u_1})g(X_{u_2})=\dfrac{\partial}{\partial u_2}\mathbb{E}^{\mathbb{P}_{[s,t]}}f(X_{s+t-u_1})g(X_{s+t-u_2})\\
                =&\dfrac{\partial}{\partial u_2}\int_{M^2}f(y)g(x)p(s+t-u_2,s+t-u_1,x,y)\mu_{s+t-u_2}(x)dxdy\\
                =&-\int_{M^2}f(y)g(x)\left((-\mathcal{A}_{u'_2})_x p(u'_2,u'_1,x,y)\mu_{u'_2}(x)+p(u'_2,u'_1,x,y)(\mathcal{A}_{u'_2})^{*}_x \mu_{u'_2}(x)\right)dxdy\\
                =&\int_{M^2}f(y)p(u'_2,u'_1,x,y)\left((\mathcal{A}_{u'_2})^{*}_x (g(x)\mu_{u'_2}(x))-g(x)(\mathcal{A}_{u'_2})^{*}_x\mu_{u'_2}(x)\right)dxdy\\
                =&\int_{M^2}f(y)\mu_{u'_1}(y)p^{-}(u_1,u_2,y,x)\\
                &\hspace{3em}\dfrac{1}{\mu_{u'_2}(x)}\left((\mathcal{A}_{u'_2})^{*}_x (g(x)\mu_{u'_2}(x))-g(x)(\mathcal{A}_{u'_2})^{*}_x\mu_{u'_2}(x)\right)dxdy,
            \end{aligned}
        \end{equation*}
        where $u'_1=s+t-u_1$, $u'_2=s+t-u_2$, so $\mathcal{A}^{-}_{u}g=\dfrac{1}{\mu_{u'}}\left(\mathcal{A}_{u'}^{*} (g\mu_{u'})-g\mathcal{A}_{u'}^{*}\mu_{u'}\right)$.
    \end{proof}

    Moreover, a straightforward calculation gives the explicit form of $\mathcal{A}_{u}^{-}$: 

    \begin{lemma}
        $\mathcal{A}_u^{-}$ acts on $C^{\infty}(M)$ as 
        \begin{equation}
            \mathcal{A}_u^{-}g=\dfrac{1}{2}\sum\limits_{i=1}^{D}\langle V^i_{u'},\nabla_{V^i_{u'}}\nabla g\rangle+\left(A_{u'}(\nabla(\ln\mu_{u'}))-b_{u'}+\nabla \mathbf{A}_{u'}\right)g,
        \end{equation}
        where $u'=s+t-u$.
    \end{lemma}
    \begin{proof}
        Denote $\hat{b}_{u'}=b_{u'}-\dfrac{1}{2}\nabla\mathbf{A}_{u'}$. 
        Note that for $g\in C^{\infty}(M)$, $\mathcal{A}_u^{*}g=\dfrac{1}{2}\nabla\cdot(A_{u'}(\nabla g))-\nabla\cdot(g\hat{b}_{u'})$. (It is shown at \autoref{operatorforms} in Appendix.) So 
        \begin{equation*}
            \begin{aligned}
                \mathcal{A}^{-}_{u}g&=\dfrac{1}{\mu_{u'}}\left(\mathcal{A}_{u'}^{*} (g\mu_{u'})-g\mathcal{A}_{u'}^{*}\mu_{u'}\right)\\
                &=\dfrac{1}{\mu_{u'}}\left(\dfrac{1}{2}\left(\nabla\cdot(A_{u'}(\nabla (g\mu_{u'})))-g\nabla\cdot(A_{u'}(\nabla \mu_{u'}))\right)-\mu_{u'}\hat{b}_{u'}(g)\right)\\
                &=\dfrac{1}{2\mu_{u'}}\left(\nabla\cdot(\mu_{u'}A_{u'}(\nabla g))+(A_{u'}(\nabla\mu_{u'}))(g)\right)-\hat{b}_{u'}(g)\\
                &=\dfrac{1}{2}\nabla\cdot(A_{u'}(\nabla g))+\dfrac{1}{2\mu_{u'}}2\langle A_{u'}(\nabla\mu_{u'}),\nabla g\rangle-\hat{b}_{u'}(g)\\
                &=\dfrac{1}{2}\nabla\cdot(A_{u'}(\nabla g))+\left(A_{u'}(\nabla(\ln\mu_{u'}))-\hat{b}_{u'}\right)g\\
                &=\dfrac{1}{2}\sum\limits_{i=1}^{D}\langle V^i_{u'},\nabla_{V^i_{u'}}\nabla g\rangle+\left(A_{u'}(\nabla(\ln\mu_{u'}))-b_{u'}+\nabla \mathbf{A}_{u'}\right)g.
            \end{aligned}
        \end{equation*}
    \end{proof}

    Note that the generator family of the time reversal process $\left\{\mathcal{A}^{-}_u\right\}$ is also a series of elliptic second-order operators and the reversal process has continuous path, 
    so the reverse process is also a diffusion process, and the proof of \autoref{reverseprocess} is completed.

    We now consider the reversibility of time-periodic processes. Ge et al. \cite{GJQ} defined periodic reversibility for a time index and 
    complete periodic reversibility for discrete time Markov chains with time-periodic transition probabilities. Here we extend this definition to diffusion processes. 
    \begin{definition}
        Given $s\neq 0$. If a periodic diffusion process $\{X_t\}$ satisfies that $(X_t)_{t\in[s,s+nT]}$ and 
        $(X_{2s+nT-t})_{t\in[s,s+nT]}$ has the same distribution for all $n\in\mathbb{N}$, then we say the process $\{X_t\}$ exhibits \emph{periodic reversibility for time index $s$}.
    
        If for all $s\in[0,T]$, the process admits periodic reversibility for time index $s$, then we say the process exhibits \emph{complete periodic reversibility}.
    \end{definition}

    In \cite{GJQ}, the authors also proved that the two types of reversibility are not equal. Here, for time-periodic diffusion processes, 
    we give the sufficient and necessary conditions for periodic reversibility. 
    Denote $\hat{b}_t=b_t-\dfrac{1}{2}\nabla \mathbf{A}_t$, and the conditions are as follows:
\begin{theorem}
    \label{thm:perrev1}
    The process exhibits periodic reversibility for time index $s$ if and only if
    \begin{equation}
    \label{eq:perrev1}
        \begin{cases}
            A_{2s+T-u}=A_{u}\\
            \nabla(\ln\mu_{u})=A^{-1}_{u}(\hat{b}_u+\hat{b}_{2s+T-u})
        \end{cases},u\in[s,s+T].
    \end{equation}
\end{theorem}

    However, for $u>s$, $\mu_u$ is determined implicitly by $A$, $b$ and $\mu_s$, rather than explicitly. 
    Therefore, we provide an alternative condition for reversibility 
    using only $A$, $b$, and the density of the initial distribution $\mu_s$. 

\begin{theorem}
    \label{thm:perrev2}
    The process exhibits periodic reversibility for time index $s$ if and only if for all $u\in[s,s+T]$, 
    \begin{equation}
    \label{eq:perrev2}
        \begin{cases}
            A_{2s+T-u}=A_{u}\\
            2A^{-1}_s\hat{b}_s=\nabla \ln \mu_s\\
            \begin{aligned}
                \dfrac{d}{du}\left(A^{-1}_u(\hat{b}_u+\hat{b}_{2s+T-u})\right)=              
                \dfrac{1}{2}\nabla&\left(\nabla\cdot\hat{b}_{2s+T-u}+\langle A^{-1}_u\hat{b}_{2s+T-u},\hat{b}_{2s+T-u}\rangle\right.\\
            &\left.-\nabla\cdot\hat{b}_{u}-\langle A^{-1}_u\hat{b}_{u},\hat{b}_{u}\rangle\right)
            \end{aligned}
        \end{cases}.
    \end{equation}
\end{theorem}

However, unlike the Markov chain case, complete periodic reversibility for diffusion process requires homogeneity. 
\begin{theorem}
    \label{thm:perrev3}
    The process exhibits complete periodic reversibility if and only if the coefficients $A$ and $b$ are time-independent, and the initial distribution $\mu_0$ satisfies 
    $\nabla \ln\mu_0=2A^{-1}\hat{b}$.
\end{theorem}

    To prove these theorems, we consider a general time-inhomogeneous diffusion process. 
    By comparing coefficients, we obtain 
    \begin{proposition}
        \label{thm:reversibility1}
        The process is reversible over the time interval $[s,t]$ if and only if 
        \begin{equation}\label{reversibility1}
            \begin{cases}
                A_{s+t-u}=A_{u}\\
                \nabla(\ln\mu_{u})=A^{-1}_{u}(\hat{b}_u+\hat{b}_{s+t-u})
            \end{cases}.
        \end{equation}
    \end{proposition}
    
    Using the Fokker-Planck equation, we derive an equivalent condition that depends on the initial distribution. 
    \begin{proposition}
        \label{thm:reversibility2}
        The process is reversible over the time interval $[s,t]$ if and only if
        \begin{equation}\label{reversibility2}
            \begin{cases}
                A_{s+t-u}=A_{u}\\
                A^{-1}_s(\hat{b}_s+\hat{b}_t)=\nabla \ln \mu_s\\
                \begin{aligned}
                    \dfrac{d}{du}\left(A^{-1}_u(\hat{b}_u+\hat{b}_{s+t-u})\right)=              
                    \dfrac{1}{2}\nabla&\left(\nabla\cdot\hat{b}_{s+t-u}+\langle A^{-1}_u\hat{b}_{s+t-u},\hat{b}_{s+t-u}\rangle\right.\\
                &\left.-\nabla\cdot\hat{b}_{u}-\langle A^{-1}_u\hat{b}_{u},\hat{b}_{u}\rangle\right)
                \end{aligned}
            \end{cases}.
        \end{equation}
    \end{proposition}
    \begin{proof}
        We only need to prove the equivalence between (\ref{reversibility1}) and (\ref{reversibility2}). 
        
        (\ref{reversibility1})$\Rightarrow$(\ref{reversibility2}): 
        Substituting $u=s$ into the second equation of (\ref{reversibility1}) yields the second equation of (\ref{reversibility2}). 
        To derive the third equation, note that $\mu_u$ satisfies $\dfrac{d}{du}\mu_u=\mathcal{A}^{*}_{u}\mu_u$, therefore 
        \begin{equation*}
            \begin{aligned}
                &\dfrac{d}{du}\left(A^{-1}_{u}(\hat{b}_u+\hat{b}_{s+t-u})\right)=\dfrac{d}{du}(\nabla(\ln\mu_u))=\nabla(\dfrac{d}{du}(\ln\mu_u))\\
                =&\nabla\left(\dfrac{1}{2\mu_u}\nabla\cdot(A_u(\nabla\mu_u)-2\mu_u\hat{b}_u)\right)\\
                =&\nabla\left(\dfrac{1}{2}(\nabla\cdot(A_u(\nabla(\ln\mu_u)))+\langle A_u(\nabla(\ln\mu_u)),\nabla(\ln\mu_u)\rangle)-\nabla\cdot\hat{b}_u-\langle \hat{b}_u,\nabla(\ln\mu_u)\rangle\right)\\
                =&\dfrac{1}{2}\nabla\left(\nabla\cdot\hat{b}_{s+t-u}+\langle A^{-1}_u\hat{b}_{s+t-u},\hat{b}_{s+t-u}\rangle
                -\nabla\cdot\hat{b}_{u}-\langle A^{-1}_u\hat{b}_{u},\hat{b}_{u}\rangle\right),
            \end{aligned}
        \end{equation*}
        and this is the third equation of (\ref{reversibility2}).

        (\ref{reversibility2})$\Rightarrow$(\ref{reversibility1}): Define 
        \begin{equation}\label{mu'-r}
            \begin{aligned}
                \tilde{\mu}_r=&\exp\left(\ln\mu_s+\dfrac{1}{2}\int_{s}^{r}\left(\nabla\cdot\hat{b}_{s+t-u}+\langle A^{-1}_u\hat{b}_{s+t-u},\hat{b}_{s+t-u}\rangle\right.\right.\\
            &\left.\left.-\nabla\cdot\hat{b}_{u}-\langle A^{-1}_u\hat{b}_{u},\hat{b}_{u}\rangle\right)du\right),
            \end{aligned}    
        \end{equation}
        then $\tilde{\mu}_r(x)$ is smooth and positive on $[s,t]\times M$. The second and third equation of (\ref{reversibility2}) imply that 
        \begin{equation*}
            \begin{cases}
                \dfrac{d}{du}\left(A^{-1}_u(\hat{b}_u+\hat{b}_{s+t-u})\right)=\dfrac{d}{du}\nabla(\ln\tilde{\mu}_u)\\
                A^{-1}_s(\hat{b}_s+\hat{b}_t)=\nabla \ln \tilde{\mu}_s,
            \end{cases}
        \end{equation*}
        so $$A^{-1}_u(\hat{b}_u+\hat{b}_{s+t-u})=\nabla \ln \tilde{\mu}_u, \qquad \forall\ u\in[s,t].$$
        Substitute this into (\ref{mu'-r}), and we get 
        $\dfrac{d}{du}\tilde{\mu}_u=\dfrac{1}{2}\nabla\cdot(A_u(\nabla\tilde{\mu}_u)-2\tilde{\mu}_u\hat{b}_u)$, which is the Fokker-Planck equation. 
        Together with $\tilde{\mu}_s=\mu_s$, we conclude $\tilde{\mu}_u=\mu_u$ for every $u\in[s,t]$, hence we derive (\ref{reversibility1}) from (\ref{reversibility2}).
    \end{proof}

    \begin{remark}
        Heuristically, one might expect that $\hat{b}_u=-\hat{b}_{s+t-u}$ is a sufficient condition for reversibility. However, this is not generally true: Substitute that into the third equation of (\ref{reversibility2}), 
        yields $\nabla(\nabla\cdot\hat{b}_u)=0$, which may not hold for arbitrary vector fields. 
        The following example illustrates a case where reversibility occurs under specific conditions:
    \end{remark}
    \begin{example}\label{example1}
        On the circle $\mathbb{S}^1=\{(\cos\theta,\sin\theta):\theta\in[0,2\pi)\}$ with Riemannian metric defined by $\langle\dfrac{\partial}{\partial\theta},\dfrac{\partial}{\partial\theta}\rangle=1$. Consider $A_u=I_1$ (the identity operator), 
        $b_u=-\nabla V+h(u)y$, where $V$ is a smooth potential function on $\mathbb{S}^1$, $y$ denotes the direction of the external force, and $h(t)$ is the time-dependent intensity of the external force, which has time period $2\pi$. 
        Then the diffusion process with coefficients $A_u$ and $b_u$ is reversible over the time interval $[0,2\pi]$ for some initial distribution if and only if 
        $$2\left(h'(u)-h'(-u)\right)y=\nabla\left((h(-u)-h(u))(\nabla\cdot y-2\langle \nabla V,y\rangle)+(h^2(-u)-h^2(u))\langle y,y\rangle\right).$$
        
        In the case where $h(u)+h(-u)=0$, the condition reduces to $\nabla\cdot y=2\langle\nabla V,y\rangle$, $y=C\exp\left(2V\right)\dfrac{\partial}{\partial\theta}$, where $C$ is a constant. 
        If $V$ is not constant, then $\hat{b}_u+\hat{b}_{2\pi-u}\neq 0$. When $h(u) \neq -h(2s-u)$ for some $u$, the process cannot be reversible over the time interval $[s,s+2\pi]$.
    \end{example}

    Now we return to the case of period coefficients. Reversibility over one time period implies reversibility over arbitrarily many time periods. 
    \begin{proposition}
        \label{periodicreverse}
        The diffusion process is reversible over the time period $[s,s+T]$ means the process must have initial distribution $\rho_s$, 
        and it is also reversible over the time interval $[s,s+nT]$ for every $n\in\mathbb{N}$.
    \end{proposition}
    \begin{proof}
        By reversibility, $\mu_s=\mu_{s+T}$. Then for every $t>s$, 
        \begin{equation*}
            \begin{aligned}
                \mu_{t+T}(y)&=\int_M p(s+T,t+T,x,y)\mu_{s+T}dx\\
                &=\int_M p(s,t,x,y)\mu_{s}dx=\mu_{t}(y),
            \end{aligned}
        \end{equation*}
        so $\mu_t$ is the periodic invariant distribution. 

        Then for $u\in[0,nT]$, $$A_{s+u}=A_{s+u_1}=A_{s+T-u_1}=A_{s+nT-u},$$ $$\nabla\ln\mu_{s+u}=\nabla\ln\mu_{s+u_1}=A^{-1}_{s+u_1}(\hat{b}_{s+u_1}+\hat{b}_{s+T-u_1})=A^{-1}_{s+u}(\hat{b}_{s+u}+\hat{b}_{s+nT-u}),$$where $u_1=u-T\left[\dfrac{u}{T}\right]$. 
        Thus, (\ref{reversibility1}) is satisfied for $t=s+nT$, and the diffusion process is reversible over time interval $[s,s+nT]$.
    \end{proof}

        Using \autoref{periodicreverse}, together with \autoref{thm:reversibility1} and \autoref{thm:reversibility2}, we deduce \autoref{thm:perrev1} and \autoref{thm:perrev2}.

    Now we are ready to prove \autoref{thm:perrev3}. 
    When the diffusion process is homogeneous with initial distribution $\rho$ satisfying $2A^{-1}\hat{b}=\nabla(\ln\rho)$, then $X_u\sim \rho(x)dx$ for every $u\in[s,t]$, and (\ref{reversibility1}) is satisfied, 
    so the process is reversible over time interval $[s,s+T]$ for every $s\in[0,T]$. 
        
    Conversely, if the process is reversible over time interval $[s,s+T]$ for every $s\in[0,T]$, then $A_T=A_{s+s+T-T}=A_{2s}$, which means $A$ is time-independent. Moreover, the periodic invariant distribution $\rho_{t}$ 
    satisfies $A_{T}^{-1}(\hat{b}_T+\hat{b}_{2s})=\nabla(\ln\rho_T)$, so $\hat{b}_{2s}$ is also time-independent. Hence, the diffusion process is homogeneous, and the invariant distribution satisfies $2A^{-1}\hat{b}=\nabla(\ln\rho)$.
    
    \begin{remark}
        However, \autoref{example1} shows that periodic reversibility for one time $s$ does not require homogeneity. 
    For example, in \autoref{example1}, if for every $s\in[0,2\pi)$, there exists $u$ such that $h(u)+h(s-u)=0$, then $\nabla(\ln\rho_T)=A^{-1}_{T}(\hat{b}_T+\hat{b}_{2s})$ holds only when $s=\dfrac{T}{2}n$, $n\in\mathbb{N}$, and the process is reversible over time interval 
    $[s,s+T]$ if and only if $s=\dfrac{T}{2}n$, $n\in\mathbb{N}$.
    \end{remark}

\section{Entropy Production Rate}\label{sec:entropy}

    
    Qian and Wang \cite{QW} studied entropy production for homogeneous diffusion defined by (\ref{defep}) 
    on compact Riemannian manifolds. 
    Here, for time-periodic diffusion processes, we present the following theorem. 
    \begin{theorem}
        \label{thm:epr}
        For every $n\in\mathbb{N}$, the sample entropy production $e_p(s,s+nT,\omega)$ is finite almost surely if and only if $A_{u}=A_{2s+T-u}$ for all $u\in[s,s+T]$, 
        and the averaged relative entropy $\dfrac{1}{nT}H\left(\mathbb{P}_{[s,s+nT]},\mathbb{P}^{-}_{[s,s+nT]}\right)$ 
        converges to the entropy production rate for time index $s$
        \begin{equation}
        \label{eq:epr}
            \begin{aligned}
                (e_p)_s&:=\dfrac{1}{2T}\int_{0}^{T}\int_M \left< A_{s+u}^{-1}(\hat{b}_{s+u}+\hat{b}_{s+T-u}-A_{s+u}\nabla\ln\rho_{s+T-u}),\right.\\
            &\hspace{7em}\left.\hat{b}_{s+u}+\hat{b}_{s+T-u}-A_{s+u}\nabla\ln\rho_{s+T-u}\right> \rho_{s+u}dxdu
            \end{aligned}   
        \end{equation}
        as $n\to\infty$.

        Moreover, the \emph{sample entropy production rate} defined by 
        $$\dfrac{1}{nT}e_p(s,s+nT,\omega)=\dfrac{1}{nT}\ln\dfrac{d\mathbb{P}_{[s,s+nT]}}{d\mathbb{P}^{-}_{[s,s+nT]}}(\omega)$$ 
        also converges to $(e_p)_s$ almost surely as $n\to\infty$.
    \end{theorem}
    
    First, we analyze the sample entropy production. We recall some key properties of diffusion processes on manifolds. 
    We study the following two cases separately:

    \textbf{Case 1: }$\mathbf{A}_{s+t-u}=\mathbf{A}_{u}$ for every $u\in [s,t]$.
    \begin{proposition}
        If $\mathbf{A}_{s+t-u}=\mathbf{A}_{u}$ for every $u\in [s,t]$, the probability measures $\mathbb{P}_{[s,t]}$ and $\mathbb{P}^{-}_{[s,t]}$ are equivialent, 
        and the sample entropy production over time interval $[s,t]$ has expression
        \begin{equation}\label{sampleep}
            e_p(s,t,\omega)=\ln{\mu_{s}(X_s)}-\ln{\mu_{t}(X_s)}-\int_{s}^{t}\sum\limits_{i=1}^{D} c_{u}^{i}dB_{u}^{i}
            +\dfrac{1}{2}\int_{s}^{t}\sum\limits_{i=1}^{D}(c_{u}^{i})^2du.
        \end{equation}
    \end{proposition}
    \begin{proof}
        By \autoref{reverseprocess}, for $Y_s\sim \mu_t(x)dx$ and $(W_u^i)$, $i=1,\cdots,D$, $u\in[s,t]$, a $D$-dimensional Brownian motion starting at time $s$ independent of $Y_s$, 
        the path of the solution to the SDE 
        \begin{equation}\label{reverseSDE1}
            dY_u=\sum\limits_{i=1}^{D}V^{i}_u dW_u^i+b^{-}_{u}du, \quad s\le u\le t
        \end{equation}
        has distribution $\mathbb{P}^{-}_{[s,t]}$. The SDE is equivalent to 
        \begin{equation}\label{reverseSDE2}
            dY_u=\sum\limits_{i=1}^{D}V^{i}_u(dW_u^i+c^{i}_{u} du)+b_udu,
        \end{equation}
        where $c^{i}_{u}=\langle A_{u}^{-1}V_{u}^{i},b^{-}_u-b_u\rangle$, $i=1,\cdots,D$.

        Now we return to the original process $X$. Since $|c^{i}_u|$ is uniformly bounded for $u\in[s,t]$, $i=1,\cdots,D$, so 
        $$Z_{s,t}(\omega)=\exp\left(\int_{s}^{t}\sum\limits_{i=1}^{D} c_{u}^{i}dB_{u}^{i}-\dfrac{1}{2}(c_{u}^{i})^2du\right)$$
        is a martingale with respect to 
        $\mathcal{G}_u=\sigma(X_s,B_r,r\in[s,u])$.
        So by CMG formula, under the probability measure $\mathbb{Q}_{[s,t]}$, 
        $\bar{B}_r^i=B_r^{i}-\int_{s}^{r}c^{i}_{u}du$ is a $D$-dimensional Brownian motion 
        independent of $X_s$, where $\dfrac{d\mathbb{Q}_{[s,t]}}{d\mathbb{P}_{[s,t]}}=Z_{s,t}$.

        Substituting $\bar{B}_u^i$ for $W_u^i$ in (\ref{reverseSDE2}), we can find that $X_u$ satisfies (\ref{reverseSDE1}). Thus, the only difference between 
        processes with distribution $\mathbb{P}^{-}_{[s,t]}$ and $\mathbb{Q}_{[s,t]}$ is the initial distribution, so 
        \begin{equation*}
            \dfrac{d\mathbb{P}^{-}_{[s,t]}}{d\mathbb{Q}_{[s,t]}}=\dfrac{\mu_t(X_s)}{\mu_s(X_s)},
        \end{equation*}
        hence $\dfrac{d\mathbb{P}_{[s,t]}}{d\mathbb{P}^{-}_{[s,t]}}=\dfrac{\mu_{s}(X_s)}{\mu_{t}(X_s)}Z_{s,t}^{-1}$, the sample entropy production is 
        $$e_p(s,t,\omega)=\ln\dfrac{\mu_{s}(X_s)}{\mu_{t}(X_s)}-\ln Z_{s,t}.$$ 
        Substituting the expression of $Z_{s,t}$ gives (\ref{sampleep}).
    \end{proof}

    \textbf{Case 2: }$\mathbf{A}_{s+t-u}\neq\mathbf{A}_{u}$ for some $u\in[s,t]$ and $x\in M$.

    \begin{proposition}\label{nonequivalence}
        When $\mathbf{A}_{s+t-u}\neq\mathbf{A}_{u}$, $\mathbb{P}_{[s,t]}$ and $\mathbb{P}^{-}_{[s,t]}$ are not equivalent.
    \end{proposition}

    The key idea of the proof is that with probability $1$ we can derive the diffusion tensor at every point along the sample path from the path itself. 
    \begin{lemma}[Short-time LIL]\label{thm:LIL}
        For every $f\in C^{\infty}(M)$ and $u\in[s,t]$, 
        \begin{equation}\label{eq:LIL}
            \limsup_{\varepsilon\to 0} \dfrac{f(X_{u+\varepsilon})-f(X_u)}{\sqrt{2|\varepsilon|\ln\ln|\varepsilon|^{-1}}}=\langle A_u(\nabla f),\nabla f\rangle(X_u)^{1/2},\quad \mathbb{P}_{[s,t]}\text{-}a.s..
        \end{equation}
    \end{lemma}
    \begin{proof}
        By It\^{o}'s formula, when $u,u+\varepsilon\in[s,t]$, 
        \begin{equation*}
            \begin{aligned}
                &f(X_{u+\varepsilon})-f(X_u)=\int_{0}^{\varepsilon}\sum\limits_{i=1}^{D}\langle\nabla f,V_{u+r}^{i}\rangle(X_{u+r}) dB^{i}_{u+r}
                +(\mathcal{A}_{u+r}f)(X_{u+r})dr\\
                :=&\RN{1}_\varepsilon+\RN{2}_\varepsilon.
            \end{aligned}
        \end{equation*}

        For $\RN{1}_\varepsilon$, by Dambis-Dubins-Schwarz theorem, we have $\RN{1}_{\varepsilon}-\RN{1}_{s-t}=\widetilde{B}_{M_\varepsilon}$ for a suitable Brownian motion $\widetilde{B}$, where 
        $M_\varepsilon=\int_{s-t}^{\varepsilon} \langle A_{u+r}(\nabla f),\nabla f\rangle(X_{u+r})dr$ is the quadratic variation. Then by the law of iterated logarithm, 
        \begin{equation}
            \limsup\limits_{\varepsilon\to 0} \dfrac{\RN{1}_{\varepsilon}}{\sqrt{2|M_0-M_\varepsilon|\ln\ln|M_0-M_\varepsilon|^{-1}}}=1,\ \mathbb{P}_{[s,t]}\text{-}a.s..
        \end{equation}
        By the pathwise continuity of $X$, 
        $\varepsilon^{-1}(M_{\varepsilon}-M_0)\to \langle A_{u}(\nabla f),\nabla f\rangle(X_{u})$ as $\varepsilon\to 0$, hence 
        \begin{equation}
            \limsup\limits_{\varepsilon\to 0} \dfrac{\RN{1}_{\varepsilon}}{\sqrt{2|\varepsilon|\ln\ln|\varepsilon|^{-1}}}=\langle A_{u}(\nabla f),\nabla f\rangle(X_{u})^{1/2},\ \mathbb{P}_{[s,t]}\text{-}a.s..
        \end{equation}

        For $\RN{2}_\varepsilon$, since $f$ is a smooth function on compact manifold, there exists a constant $C$ such that $|\RN{2}_\varepsilon|\le C|\varepsilon|$. So 
        \begin{equation}
            \limsup\limits_{\varepsilon\to 0} \dfrac{\RN{2}_{\varepsilon}}{\sqrt{2|\varepsilon|\ln\ln|\varepsilon|^{-1}}}=0,\ \mathbb{P}_{[s,t]}\text{-}a.s..
        \end{equation}
        Combining with the result of $\RN{1}_\varepsilon$ gives the proof of (\ref{eq:LIL}). 
        
    \end{proof}
    \begin{remark}
        Using the same method, one can prove that (\ref{eq:LIL}) also holds for $f\in C_0^{\infty}(\mathbb{R}^d)$ when the diffusion process is on $\mathbb{R}^d$.
    \end{remark}

    For the reverse process, using the same method, we have 
    \begin{corollary}\label{thm:revLIL}
        For every $f\in C^{\infty}(M)$ and $u\in[s,t]$, 
        $$\limsup_{\varepsilon\to 0} \dfrac{f(X_{u+\varepsilon})-f(X_u)}{\sqrt{2|\varepsilon|\ln\ln|\varepsilon|^{-1}}}=\langle A_{s+t-u}(\nabla f),\nabla f\rangle(X_u)^{1/2},\quad \mathbb{P}^{-}_{[s,t]}\text{-}a.s.$$
    \end{corollary}

    Now we can finish the proof of \autoref{nonequivalence}. 
    \begin{proof}[Proof of \autoref{nonequivalence}]
        When $\mathbf{A}_{s+t-u}(x)\neq\mathbf{A}_u(x)$ for some $u\in[s,t]$, $x\in M$, there exists a tangent vector $W\in T_xM$ such that 
        $$\langle A_u(x)(W),W\rangle\neq \langle A_{s+t-u}(x)(W),W\rangle.$$ 
        
        Let $f$ be a smooth function on $M$ such that $(\nabla f)(x)=W$ (the existence is proved as \autoref{gradatpoint} in Appendix). 
        Define $C_u(y)=\langle A_u(\nabla f),\nabla f\rangle^{1/2}(y)$, $y\in M$, then $f$ satisfies $C_u(x)\neq C_{s+t-u}(x)$. 
        WLOG we assume that $C_u(x)<C_{s+t-u}(x)$. 
        By the smoothness of $A$ and $f$, there exists an open set $U$ containing $x$ such that $|C_u(y)-C_u(x)|,|C_{s+t-u}(y)-C_{s+t-u}(x)|
        <\dfrac{1}{3}(C_{s+t-u}(x)-C_u(x))$ for all $y\in U$. 

        Consider the event $$\mathcal{K}=\left\{\limsup\limits_{\varepsilon\to 0} \dfrac{f(X_{u+\varepsilon})-f(X_u)}{\sqrt{2|\varepsilon|\ln\ln|\varepsilon|^{-1}}}>
        \dfrac{1}{2}(C_{s+t-u}(x)+C_u(x))\right\}.$$ 
        
        By \autoref{thm:LIL}, the $\mathbb{P}_{[s,t]}$-almost sure limit of the left hand side of $K$ is $C_u(X_u)$, so 
        $K$ is almost true under $\mathbb{P}_{[s,t]}$ on $\{X_u\in U\}$, so 
        $\mathbb{P}_{[s,t]}(\mathcal{K}\cap\{X_u\in U\})=\mathbb{P}_{[s,t]}(\{X_u\in U\})=\int_M\int_U p(x,y,s,t)\mu_s(x)dydx>0$ by the positivity of $p$. 
        However, by \autoref{thm:revLIL}, the $\mathbb{P}_{[s,t]}^{-}$-almost sure limit of the left hand side of $\mathcal{K}$ 
        is $C_{s+t-u}(X_u)$, so $K$ is almost false under $\mathbb{P}^{-}_{[s,t]}$ on $\{X_u\in U\}$, so 
        $\mathbb{P}^{-}_{[s,t]}(\mathcal{K}\cap\{X_u\in U\})=0$. This means $\mathbb{P}_{[s,t]}$ and $\mathbb{P}^{-}_{[s,t]}$ are not equivalent.
    \end{proof}

    \begin{remark}
        If there exists $u\in[s,t]$ such that $A_u\neq A_{s+t-u}$ holds almost everywhere on $M$, $\mathbb{P}_{[s,t]}$ and $\mathbb{P}^{-}_{[s,t]}$ are mutually singular: 
        We can find $f\in C^{\infty}(M)$ such that 
        $$N=\left\{x:\langle A_u(\nabla f),\nabla f\rangle=\langle A_{s+t-u}(\nabla f),\nabla f\rangle\right\}$$
        is a Lebesgue null set on $M$ (see \autoref{nowhereequal} in Appendix), hence 
        \begin{equation*}
            \begin{aligned}
                 &\mathbb{P}_{[s,t]}\left(\left\{\limsup_{\varepsilon\to 0} \dfrac{f(X_{u+\varepsilon})-f(X_u)}{\sqrt{2|\varepsilon|\ln\ln|\varepsilon|^{-1}}}=
                \langle A_{s+t-u}(\nabla f),\nabla f\rangle(X_u)^{1/2}\right\}\right)\\
                \le & \mathbb{P}_{[s,t]}(X_u\in N)=\int_N \mu_u(x)dx=0,
            \end{aligned}
        \end{equation*}
        but the set has probability $1$ under $\mathbb{P}^{-}_{[s,t]}$, so $\mathbb{P}_{[s,t]}$ and $\mathbb{P}^{-}_{[s,t]}$ are mutually singular.

    \end{remark}

    Now we return to the periodic coefficients case. For every $n$, $e_p(s,s+nT,\omega)$ is finite almost surely if and only if $\mathbf{A}_{u}=\mathbf{A}_{T+2s-u}$ for every $u\in[s,s+T]$.
        By periodicity, 
        this equals to $\mathbf{A}_{u}=\mathbf{A}_{T+2s-u}$ for every $u\in[s,s+T]$. 

        When the initial distribution is $\rho_0(x)dx$, the distribution of $X_{s+nT}$ is $\rho_s(x)dx$ for every $n\in\mathbb{N}$. 
        So 
        \begin{equation}\label{sampleep-inv}
            e_p(s,s+nT,\omega)=-\int_{s}^{s+nT}\sum\limits_{i=1}^{D} c_{u}^{i}(X_u)dB_{u}^{i}
            +\dfrac{1}{2}\int_{s}^{s+nT}\sum\limits_{i=1}^{D}(c_{u}^{i})^2(X_u)du.
        \end{equation}
        
        Then the relative entropy 
        \begin{equation*}
            \begin{aligned}
                &H\left(\mathbb{P}_{[s,s+nT]},\mathbb{P}^{-}_{[s,s+nT]}\right)=\int \ln\dfrac{d\mathbb{P}_{[s,s+nT]}}{d\mathbb{P}^{-}_{[s,s+nT]}} d\mathbb{P}_{[s,s+nT]}\\
                =&\int e_p(s,s+nT,\omega)d\mathbb{P}_{[s,s+nT]}=\dfrac{n}{2}\int_{0}^{T}\int_M \sum\limits_{i=1}^{D}(c_{s+u}^i)^2(x)\rho_{s+u}dxdu.
            \end{aligned}
        \end{equation*}

        So 
        $$(e_p)_s=\dfrac{1}{2T}\int_{0}^{T}\int_M \sum\limits_{i=1}^{D}(c_{s+u}^i)^2(x)\rho_{s+u}dxdu.$$

        Recall that $\sum\limits_{i=1}^{D}(c_{s+u}^i)^2(x)=\langle A_{s+u}^{-1}(b_{s+u}^{-}-b_{s+u}),b_{s+u}^{-}-b_{s+u}\rangle$, $b_{s+u}^{-}-b_{s+u}=-\hat{b}_{s+u}-\hat{b}_{s+T-u}+A_{s+u}(\nabla\ln\rho_{s+T-u})$, 
        so $\dfrac{1}{nT} H\left(\mathbb{P}_{[s,s+nT]},\mathbb{P}^{-}_{[s,s+nT]}\right)=(e_p)_s$
        
        Now we prove the almost sure limit. 
        The first term in (\ref{sampleep-inv}) is a local martingale with quadratic variation 
        $$\int_{s}^{s+nT}\sum\limits_{i=1}^{D}(c_{u}^{i})^2(X_u)du\le C_3n,$$
        so the stochastic integral forms a continuous martingale. Moreover, for $\delta>0$, 
        $$P\left(2^{-m}\max\limits_{2^m\le n\le 2^{m+1}}\left|-\int_{s}^{s+nT}\sum\limits_{i=1}^{D} c_{u}^{i}(X_u)dB_{u}^{i}\right|>\delta\right)\le 2^{1-m}C_3,$$
        so $$P\left(2^{-m}\max\limits_{2^m\le n\le 2^{m+1}}\left|-\int_{s}^{s+nT}\sum\limits_{i=1}^{D} c_{u}^{i}(X_u)dB_{u}^{i}\right|>\delta,\ \rm{i.o.}\right)=0,$$
        hence 
        \begin{equation}\label{epras1}
            -\dfrac{1}{nT}\int_{s}^{s+nT}\sum\limits_{i=1}^{D} c_{u}^{i}(X_u)dB_{u}^{i}\to 0,\ n\to\infty,\ a.s..
        \end{equation}
        
        As for the second term in (\ref{sampleep-inv}), $\sum\limits_{i=1}^{D}(c_u^i)^2(x)$ is a smooth function of $u$ and $x$, and has period $T$ for the parameter $u$. So by \autoref{ergodic}, 
        \begin{equation}\label{epras2}
            \dfrac{1}{2nT}\int_{s}^{s+nT} \sum\limits_{i=1}^{D}(c_u^i)^2(X_u)du\to (e_p)_s,\ n\to\infty,\ a.s.,
        \end{equation}
        combining (\ref{epras1}) and (\ref{epras2}) gives the almost sure convergence.
    
    

    Now we prove \autoref{thm:epr} for arbitrary smooth initial distribution. 
    Recall (\ref{sampleep}), the expression of $e_p(s,s+nT,\omega)$, 
        we observe that $b_{u}^{-}-b_{u}=-\hat{b}_{u}-\hat{b}_{2s+T-u}+A_u\nabla\ln\mu_{T-u}$ is not necessarily periodic here, so we cannot use the ergodic theorem directly. 
        However, by \autoref{expconvergence}, $|\mu_u-\rho_u|,|\nabla(\ln\mu_u)-\nabla(\ln\rho_u)|\le Ce^{-\varepsilon(u-s)}$ for some $C,\varepsilon>0,\ u>s$.

        Denote $\bar{c}_u^i=\langle A_u^{-1}V_u^i,A_u\nabla(\ln\rho_{2s+nT-u})-\hat{b}_{2s+nT-u}-\hat{b}_{u}\rangle$, which equals to $c_u^i$ when $X_0\sim\rho_0(x)dx$. 
        Then $\bar{c}_u^i$ is time-periodic, so by \autoref{ergodic}, (\ref{epras2}) holds for $\bar{c}_u^i$. Note that 
        \begin{equation*}
            \begin{aligned}
                &\left|\sum\limits_{i=1}^{D}(c_{u}^i)^2(x)-\sum\limits_{i=1}^{D}(\bar{c}_{u}^i)^2(x)\right|\\
                =&\bigg|\Big\langle \nabla\ln\mu_{2s+nT-u}-\nabla\ln\rho_{2s+nT-u},A_u(\nabla\ln\mu_{2s+nT-u}+\nabla\ln\rho_{2s+nT-u})\\
                &-2(\hat{b}_{2s+nT-u}+\hat{b}_{u})\Big\rangle\bigg|\\
                \le& C_4e^{-\varepsilon(u-s)},
            \end{aligned}
        \end{equation*}
        so
        $$\int_{s}^{s+nT}\left|\sum\limits_{i=1}^{D}(c_{u}^{i})^2(X_u)-(\bar{c}_{u}^{i})^2(X_u)\right|du\le \int_{s}^{s+nT}C_4e^{-\varepsilon(s+nT-u)}du<C_4.$$

        Therefore, (\ref{epras2}) also holds for $c_u^i$, and there exists constant $C'_3\in(0,+\infty)$ such that 
        $$\int_{s}^{s+nT}\sum\limits_{i=1}^{D}(c_{u}^{i})^2(X_u)du\le C'_3n,$$
        and (\ref{epras1}) can be derived. 
        
        Note that $\mu_t(x)\in[c_0,C_0]$ for every $t$, so $\ln\mu_s(X_s)-\ln\mu_{s+nT}(X_s)$ is bounded, and 
        $$\dfrac{1}{nT}(\ln\mu_s(X_s)-\ln\mu_{s+nT}(X_s))\to 0,\quad n\to\infty,$$
        hence 
        $\dfrac{1}{nT}e_p(s,s+nT,\omega)$ converges $(e_p)_s$ almost surely as $n\to\infty$. 

        As for the relative entropy, we have 
        \begin{equation*}
            \begin{aligned}
                &H\left(\mathbb{P}_{[s,s+nT]},\mathbb{P}^{-}_{[s,s+nT]}\right)=Ee_p(s,s+nT,\omega)\\
                =&E(\ln\mu_s(X_s)-\ln\mu_{s+nT}(X_s))+E\int_{s}^{s+nT}\dfrac{1}{2}\sum\limits_{i=1}^{D}(c_{u}^i)^2(X_u)du.
            \end{aligned}
        \end{equation*}
        
        Note that $\ln\mu_{s+nT}$ is uniformly bounded, so 
        $$\dfrac{1}{nT}\big|E(\ln\mu_s(X_s)-\ln\mu_{s+nT}(X_s))\big|\to 0,\quad n\to\infty.$$ 
        
        Moreover, $\dfrac{1}{2nT}\int_{s}^{s+nT}\sum\limits_{i=1}^{D}(c_{u}^i)^2(X_u)du$ is bounded and converges to $(e_p)_s$ almost surely, so the expectation also converges to $(e_p)_s$, 
        hence the average relative entropy converges to $(e_p)_s$.

\section{Circulation Decomposition}\label{sec:circdecomposition}
    Manabe \cite{M} studied the winding of the path of drifted Brownian motion on a Riemannian manifold around homology cycles. 
    Assume that the first homology group $H_1(M,\mathbb{R})$ has a finite basis $\{c_1,c_2,\cdots,c_{b_1}\}$, 
    where $b_1$ is the first Betti number of $M$, and each $c_k$ is a smooth closed curve representing a homology class. By the de Rham dual theorem and the Hodge theorem, there exists a unique 
    set of harmonic 1-forms 
    $\alpha_1,\alpha_2,\cdots,\alpha_{b_1}$ such that $\int_{c_j}\alpha_k=\delta_{jk}$ for $j,k=1,2,\cdots,b_1$. Then, up to a constant depending only on $M$, the winding number of path $X[0,t]$ around $c_k$ is given by 
    \begin{equation}
        N_k(t,\omega)=\int_{X[0,t]}\alpha_k=\int_{0}^{t}\alpha_k(\circ dX_u),
    \end{equation}
    and we call the time-average $t^{-1}N_k(t,\omega)$ \emph{sample rotation number} around $c_k$. 

    For time-periodic diffusion processes, the sample rotation numbers satisfy the strong law of large numbers.

    \begin{theorem}
        \label{thm:averagerotnum}
        The sample rotation number around $c_k$ almost surely converges to the \emph{rotation number}, which is the average speed that the probability flux winds around $c_k$
        \begin{equation}
        \label{eq:averagerotnum}
            r_k=\dfrac{1}{T}\int_{0}^{T}\int_M \alpha_k\left(J_u\right)dxdu,
        \end{equation}
        where $J_u(x):=\rho_u\hat{b}_u-\dfrac{1}{2}A_u(\nabla\rho_u)$ is the corresponding probability flux when the initial distribution is $\rho_0$.
    \end{theorem}
    \begin{remark}
        Rotation numbers characterize the long-time oriented motion of diffusion paths along those nontrivial cycles. 
        When these cycles represent periodic spatial directions, such as in Brownian motor models, 
        non-zero rotation numbers correspond to the flow of directed transport in Brownian motors \cite{Rei2002}.
    \end{remark}

    \begin{proof}
    Using the same method in Manabe \cite{M}, we can give the up-to-constant expression of winding numbers 
    \begin{equation*}
        \begin{aligned}
            N_k(t,\omega)&=\int_{0}^{t}\alpha_k(\circ dX_u)=\int_{0}^{t}\sum_{i=1}^{D}\alpha_k(V_u^i)\circ dB_u^i+\alpha_k(\bar{b}_u)du\\
            &=\int_{0}^{t}\sum_{i=1}^{D}\alpha_k(V_u^i)dB_u^i+\dfrac{1}{2}\sum_{i=1}^{D}\left(V_u^i(\alpha_k(V_u^i))-\alpha_k(\nabla_{V_u^i}V_u^i)\right)du+\alpha_k(b_u)du\\
            &=\int_{0}^{t}\sum_{i=1}^{D}\alpha_k(V_u^i)dB_u^i+\int_{0}^{t} \left(\dfrac{1}{2}\nabla\cdot (A_u(\alpha_k^{*}))+\alpha_k(\hat{b}_u)\right)du,
        \end{aligned}
    \end{equation*}
    where $\alpha_k^*$ is the dual vector field of $\alpha_k$. 

        Note that the first term of $N_k(t,\omega)$ is a local martingale with quadratic variation 
        $\displaystyle\int_{0}^{t}\sum\limits_{i=1}^{D}(\alpha_k(V_u^i))^2du\le Ct$, so 
        $\lim\limits_{t\to\infty}\dfrac{1}{t}\displaystyle\int_{0}^{t}\sum\limits_{i=1}^{D}\alpha_k(V_u^i)dB_u^i=0,\ a.s.$. By \autoref{ergodic}, the time average 
        of the second term of $N_k(t,\omega)$ converges almost surely to $r_k=\dfrac{1}{T}\displaystyle\int_{0}^{T}\int_M \left(\dfrac{1}{2}\nabla\cdot (A_u(\alpha_k^{*}))+\alpha_k(\hat{b}_u)\right)\rho_udxdu$, 
        so $\dfrac{1}{t}N_k(t,\omega)$ converges to $r_k$ almost surely. 
        
        Then we show that $r_k$ has the expression (\ref{eq:averagerotnum}) 
        \begin{equation*}
            \begin{aligned}
                r_k&=\dfrac{1}{T}\int_{0}^{T}\int_M \left(\dfrac{1}{2}\nabla\cdot (A_u(\alpha_k^{*}))+\alpha_k(\hat{b}_u)\right)\rho_udxdu\\
                &=\dfrac{1}{T}\int_{0}^{T}\int_M \alpha_k(\rho_u\hat{b}_u)dxdu-\dfrac{1}{2T}\int_{0}^{T}\int_M \left<A_u(\alpha_k^{*}),\nabla\rho_u\right>dxdu\\
                &=\dfrac{1}{T}\int_{0}^{T}\int_M \alpha_k\left(\rho_u\hat{b}_u-\dfrac{1}{2}A_u(\nabla\rho_u)\right)dxdu.
            \end{aligned}
        \end{equation*}
    \end{proof}
    
    Qian and Wang \cite{QW} established a circulation decomposition for entropy production for homogeneous drifted Brownian motion, demonstrating that 
    the entropy production rate can be expressed in terms of the rotation numbers and hidden circulation of the process. In the remainder of this section, we extend their result 
    to time-periodic case. 

    Assume that the diffusion tensor $A_s$ is positive definite and time-independent, denoted simply by $A$. 
    Consequently, the entropy production rate $(e_p)_s$ is finite for every $s\in[0,T]$, and we consider the 
    \emph{complete entropy production rate} defined by 
    \begin{equation}\label{eq:completeep}
        \bar{e}_p=\dfrac{1}{T}\int_{0}^{T} (e_p)_sds.
    \end{equation}
    
    We now present the following circulation decomposition theorem.
\begin{theorem}
    \label{thm:circdecomp}
    When the diffusion tensor is time-independent, 
    the complete entropy production rate $\bar{e}_p$ can be decomposed into three parts 
    \begin{equation}
    \label{eq:circdecomp}
        \bar{e}_p=I+2\sum\limits_{k=1}^{b_1}a_kr_k+2r_0,
    \end{equation}
    where $$I:=\dfrac{1}{2T^2}\int_{[0,T]^2}\int_M \left<A^{-1}(b_s-b_u),b_s-b_u\right>\rho_sdxdsdu$$ quantifies the time inhomogeneity, 
    $$r_0=a.s.\mbox{-}\lim\limits_{t\to\infty}\dfrac{1}{t}\int_{0}^{t}\left<R,\circ dX_u\right>$$
    is the hidden circulation defined as the average speed of the path going along the divergence-free vector field $R$ arising from 
    the Helmholtz-Hodge decomposition of the time-averaged drift vector field 
    $X=A^{-1}\left(\dfrac{1}{T}\int_{0}^{T}\hat{b}_udu\right)$, and the coefficients $(a_k)_{k=1}^{b_1}$ are given by 
    $$(a_1,\cdots,a_{b_1})'=((\alpha_i,\alpha_j))_{1\le i,j\le b_1}^{-1}((X_{*},\alpha_1),\cdots,(X_{*},\alpha_{b_1}))',$$
    where $(\cdot,\cdot)$ stands for the inner product between 1-forms.
\end{theorem}

\begin{remark}
   If the drift vector field $b$ is also time-independent, then $I=0$, (\ref{eq:circdecomp}) reduces to the circulation decomposition established in \cite{QW}.   
\end{remark}
    

        The first step in the proof of \autoref{thm:circdecomp} is to give an another expression of $(e_p)_s$.
        \begin{lemma}
            The entropy production rate for time index $s$ can be expressed as 
            \begin{equation}\label{eq:epr2}
                \begin{aligned}
                    (e_p)_s&=\dfrac{1}{T}\int_{0}^{T}\int_M \left(\dfrac{1}{2}\left< A_{s+u}^{-1}(\hat{b}_{s+u}+\hat{b}_{s+T-u}),\hat{b}_{s+u}+\hat{b}_{s+T-u}\right>\right.\\
                    &\hspace{7em}\left.+\nabla\cdot \hat{b}_{s+T-u}\right) \rho_{s+u}dxdu.
                \end{aligned}
            \end{equation}
        \end{lemma}
        \begin{proof}
            By (\ref{eq:epr}), we have 
        \begin{equation*}
            \begin{aligned}
                (e_p)_s&=\dfrac{1}{2T}\int_{0}^{T}\int_M \left< A_{s+u}^{-1}(\hat{b}_{s+u}+\hat{b}_{s+T-u}-A_{s+u}\nabla\ln\rho_{s+T-u}),\right.\\
            &\hspace{7em}\left.\hat{b}_{s+u}+\hat{b}_{s+T-u}-A_{s+u}\nabla\ln\rho_{s+T-u}\right> \rho_{s+u}dxdu\\
            &=\dfrac{1}{2T}\int_{0}^{T}\int_M \left< A_{s+u}^{-1}(\hat{b}_{s+u}+\hat{b}_{s+T-u}),\hat{b}_{s+u}+\hat{b}_{s+T-u}\right> \rho_{s+u}dxdu\\
            &\quad +\dfrac{1}{2T}\int_{0}^{T}\int_M \left<\nabla\ln\rho_{s+T-u},A_{s+u}\nabla\ln\rho_{s+T-u}-2\hat{b}_{s+u}-2\hat{b}_{s+T-u}\right>\rho_{s+u}dxdu.\\
            \end{aligned}
        \end{equation*}

        Notice that 
        \begin{equation*}
            \begin{aligned}
                &\dfrac{\partial}{\partial u}\ln\rho_{s+T-u}=-\dfrac{1}{2\rho_{s+T-u}}\nabla\cdot\left(A_{s+u}(\nabla\rho_{s+T-u})-2\rho_{s+T-u}\hat{b}_{s+T-u}\right)\\
                =&-\dfrac{1}{2}\nabla\cdot(A_u(\nabla\ln\rho_{s+T-u}))-\dfrac{1}{2}\langle A_u(\nabla\ln\rho_{s+T-u}),\nabla\ln\rho_{s+T-u}\rangle\\
                &+\nabla\cdot\hat{b}_{s+T-u}+\langle \hat{b}_{s+T-u},\nabla\ln\rho_{s+T-u}\rangle,
            \end{aligned}
        \end{equation*}
        so 
        \begin{equation*}
            \begin{aligned}
            &\dfrac{1}{2T}\int_{0}^{T}\int_M \left<\nabla\ln\rho_{s+T-u},A_{s+u}\nabla\ln\rho_{s+T-u}-2\hat{b}_{s+u}-2\hat{b}_{s+T-u}\right>\rho_{s+u}dxdu\\
            =&\dfrac{1}{T}\int_{0}^{T}\int_M \left(\left<\nabla\ln\rho_{s+T-u},-\hat{b}_{s+u}\right>-\nabla\cdot \left(\dfrac{1}{2}A_{s+u}\nabla\ln\rho_{s+T-u}\right)\right.\\
            &\hspace{5em}\left.-\dfrac{\partial}{\partial u} \ln\rho_{s+T-u}+\nabla\cdot\hat{b}_{s+T-u}\right)\rho_{s+u}dxdu\\
            =&\dfrac{1}{T}\int_{0}^{T}\int_M \left<\nabla\ln\rho_{s+T-u},-\rho_{s+u}\hat{b}_{s+u}+\dfrac{1}{2}A_{s+u}\nabla\rho_{s+u}\right>dxdu\\
            &+\dfrac{1}{T}\int_{0}^{T}\int_M \left(-\dfrac{\partial}{\partial u} \ln\rho_{s+T-u}+\nabla\cdot \hat{b}_{s+T-u}\right)\rho_{s+u}dxdu\\
            =&\dfrac{1}{T}\int_{0}^{T}\int_M \left(-\ln\rho_{s+T-u}\dfrac{\partial}{\partial u}\rho_{s+u}-\rho_{s+u}\dfrac{\partial}{\partial u} \ln\rho_{s+T-u}\right)dxdu\\
            &+\dfrac{1}{T}\int_{0}^{T}\int_M \left(\nabla\cdot \hat{b}_{s+T-u}\right) \rho_{s+u}dxdu\\
            =&\dfrac{1}{T}\int_{0}^{T}\int_M \left(\nabla\cdot \hat{b}_{s+T-u}\right) \rho_{s+u}dxdu,\\
            \end{aligned}
        \end{equation*}
        hence $(e_p)_s$ has the form (\ref{eq:epr2}).
        \end{proof}
        
        Hence, the complete entropy production $\bar{e}_p$ can be expressed as 
        \begin{equation*}
            \begin{aligned}
                \bar{e}_p&=\dfrac{1}{T}\int_{0}^{T}(e_p)_sds\\
                &=\dfrac{1}{T^2}\int_{0}^{T}\int_{0}^{T}\int_M \left(\dfrac{1}{2}\left< A_{s+u}^{-1}(\hat{b}_{s+u}+\hat{b}_{s+T-u}),\hat{b}_{s+u}+\hat{b}_{s+T-u}\right>\right.\\
                &\hspace{9em}+\left.\nabla\cdot \hat{b}_{s+T-u}\right) \rho_{s+u}dxduds.
            \end{aligned}
        \end{equation*}

        Note that when $(s\modT,u\modT)$ has uniform distribution on $\mathbb{S}^2$, 
        $((s+u)\modT,(s+T-u)\modT)$ also has uniform distribution on $\mathbb{S}^2$, so 
        \begin{equation*}
            \begin{aligned}
                \bar{e}_p&=\dfrac{1}{T^2}\int_{0}^{T}\int_{0}^{T}\int_M \left(\dfrac{1}{2}\left< A^{-1}(\hat{b}_{s}+\hat{b}_{u}),\hat{b}_{s}+\hat{b}_{u}\right>+\nabla\cdot \hat{b}_{u}\right)\rho_{s}dxdsdu\\
                &=I+\dfrac{1}{T^2}\int_{0}^{T}\int_{0}^{T}\int_M \left(2\left< A^{-1}\hat{b}_{u},\hat{b}_{s}\right>+\nabla\cdot \hat{b}_{u}\right)\rho_{s}dxdsdu\\
                &=I+\dfrac{1}{T^2}\int_{0}^{T}\int_{0}^{T}\int_M \left< A^{-1}\hat{b}_{u},2\rho_s\hat{b}_{s}-A\nabla\rho_s\right>dxdsdu\\
                &=I+\dfrac{2}{T}\int_{0}^{T}\int_M X_*(J_s)dxds.\\
            \end{aligned}
        \end{equation*}

        Now we show that $\dfrac{2}{T}\int_{0}^{T}\int_M X_*(J_s)dxds$ gives the second and third term of (\ref{eq:circdecomp}). 
        By Helmholtz-Hodge decomposition, $X_*$ can be decomposed into three parts: $X_*=\alpha+\beta+\gamma$, where $\alpha$ is harmonic 1-form, $\beta$ is 
        exact 1-form, $\gamma$ is co-exact 1-form. As a result, $\dfrac{2}{T}\int_{0}^{T}\int_M X_*(J_s)dxds$ can be decomposed into three terms.

        For $\dfrac{2}{T}\int_{0}^{T}\int_M \alpha(J_s)dxds$, 
        since $\alpha$ is a harmonic 1-form, by de Rham dual theorem, $\alpha$ is a linear sum of $\alpha_k$: $\alpha=\sum\limits_{k=1}^{b_1}a_k\alpha_k$, 
        and the coefficients $a_k$ can be derived from $X_*$: $(X_*,\alpha_l)=\sum\limits_{k=1}^{b_1}(\alpha_k,\alpha_l)a_k$. 
        So $$(a_1,\cdots,a_{b_1})'=((\alpha_i,\alpha_j))_{1\le i,j\le b_1}^{-1}((X_{*},\alpha_1),\cdots,(X_{*},\alpha_{b_1}))',$$ 
        and  
        $$\dfrac{2}{T}\int_{0}^{T}\int_M \alpha(J_s)dxds=\sum\limits_{k=1}^{b_1}\dfrac{2a_k}{T}\int_{0}^{T}\int_M \alpha_k(J_s)dxds
        =\sum\limits_{i=1}^{b_1}2a_k r_k.$$    

        For $\dfrac{2}{T}\int_{0}^{T}\int_M \beta(J_s)dxds$, 
        since $\beta$ is an exact 1-form, $\beta=df$ for some $f\in C^{\infty}(M)$. 
        Therefore, 
        \begin{equation*}
            \begin{aligned}
                &\dfrac{2}{T}\int_{0}^{T}\int_M \beta(J_s)dxds=\dfrac{2}{T}\int_{0}^{T}\int_M df(J_s)dxds\\
                =&\dfrac{2}{T}\int_{0}^{T}\int_M -f \nabla\cdot J_sdxds=\dfrac{2}{T}\int_{0}^{T}\int_M f \dfrac{\partial}{\partial s}\rho_sdxds\\
                =&\dfrac{2}{T}\int_M f\cdot 0dx=0.
            \end{aligned}
        \end{equation*}

        For $\dfrac{2}{T}\int_{0}^{T}\int_M \gamma\left(J_u\right)dxdu$, similar to \autoref{thm:averagerotnum}, we derive 
        \begin{equation*}
            r_0=\dfrac{1}{T}\int_{0}^{T}\int_M \left<R,J_u\right>dxdu.
        \end{equation*}

        Since $R=\gamma^{*}$, it follows that $\dfrac{2}{T}\int_{0}^{T}\int_M \gamma\left(J_u\right)dxdu=2r_0$.
                
        Thus, $\dfrac{2}{T}\int_{0}^{T}\int_M X_*(J_s)dxds$ decomposes as 
        $2\sum\limits_{k=1}^{b_1}a_k r_k+0+2r_0$, which completes the proof of \autoref{thm:circdecomp}.

        \begin{remark}
            $a_ir_i$ in (\ref{eq:circdecomp}) can be negative: 
            On circle $\mathbb{S}^1=\{(\cos\theta,\sin\theta):\theta\in[0,2\pi)\}$, $a_1r_1$ is not necessarily nonnegative. 
            Consider the process with coefficients $A_u=I_1$, $b_u=-1+\dfrac{a+F'(\theta+u)}{2F(\theta+u)}$, where $a\in\mathbb{R}$ is constant, $F>0$ is a smooth function with period $2\pi$ satisfying $\int_{0}^{2\pi} F(x)dx=1$. 
            Then one can check that the periodic invariant distribution of the process can be expressed as  
            $d\rho_u=F(u+\theta)d\theta.$

            Then 
            $$a_1=\dfrac{1}{2\pi}\int_{0}^{2\pi}\int_{0}^{2\pi}b_u(\theta) d\theta du=-2\pi+\dfrac{a}{2}\int_{0}^{2\pi} \dfrac{1}{F(x)}dx,$$ 
            $$r_1=\dfrac{1}{2\pi}\int_{0}^{2\pi}\int_{0}^{2\pi}\left(\rho_ub_u-\dfrac{1}{2}\nabla\rho_u\right) d\theta du=-1+\pi a.$$

            If $4\pi\left(\displaystyle\int_{0}^{2\pi} \dfrac{1}{F(x)}dx\right)^{-1}<a<\dfrac{1}{\pi}$, then $r_1<0$, $a_1>0$, and $a_1r_1<0$. 
            An example is that $F(x)=\dfrac{1}{4\pi}(2+\cos x)$, $a=\dfrac{9}{10\pi}\in\left(\dfrac{\sqrt{3}}{2\pi},\dfrac{1}{\pi}\right)$.

        \end{remark}
        \begin{corollary}
            Assume that $X_0\sim \rho_0$. Then the process exhibits complete periodic reversibility if and only if the time inhomogeneity term $I$ and the rotation terms $r_0,r_1,\cdots,r_{b_1}$ all vanish.
        \end{corollary}
        \begin{proof}
            If the process exhibits complete periodic reversibility, then by \autoref{thm:perrev3}, $\hat{b}_s$ and $\rho_s$ must be time-independent, so the probability flux $J_s$ must be $0$, and $I,r_0,r_1,\cdots,r_{b_1}$ all vanish. 
            Conversely, if $I,r_0,r_1,\cdots,r_{b_1}$ all vanish, then by \autoref{thm:circdecomp}, $\bar{e}_p=0$, so the process is completely reversible.
        \end{proof}

\section{An Illustrative Example}\label{sec:mainexample}
    Here we choose an example where we can compute all the quantities analyzed before.
    
    Consider a diffusion process on the circle $\mathbb{S}^1=\{(\cos\theta,\sin\theta):\theta\in[0,2\pi)\}$ endowed with Riemannian metric $\langle\dfrac{\partial}{\partial\theta},\dfrac{\partial}{\partial\theta}\rangle=1$. 
    Let the process be defined by coefficients $A_u=I_1$ (the identity operator), 
$b_u=\left(-1+\dfrac{8-\sin(\theta+u)}{2(2+\cos(\theta+u))}\right)\Pian{\theta}$, which have time period $T=2\pi$. 
One can verify that $$d\rho_u=\dfrac{1}{4\pi}(2+\cos(\theta+u))d\theta$$
is the periodic invariant distribution. It is noteworthy that $-1+\dfrac{8-\sin(\theta+u)}{2(2+\cos(\theta+u))}>0$ for all $\theta,u\in[0,2\pi)$, so the drift vector is always counterclockwise.
However, the maximum point of the density function of periodic invariant distribution occurs at $\theta=2\pi-u$, which moves clockwise.

Then we calculate the entropy production rate  
\begin{equation*}
    \begin{aligned}
        (e_p)_s&=\dfrac{1}{2T}\int_{0}^{T}\int_{0}^{2\pi} \bigg(-2+\dfrac{8-\sin(\theta+s+u)}{2(2+\cos(\theta+s+u))}+\dfrac{8-\sin(\theta+s-u)}{2(2+\cos(\theta+s-u))}\\
        &\hspace{7.7em}-\dfrac{-\sin(\theta+s-u)}{2+\cos(\theta+s-u)}\bigg)^2\rho_{s+u}d\theta du\\
        &=\dfrac{1}{16\pi^2}\int_{0}^{2\pi}\int_{0}^{2\pi} \bigg(-2+\dfrac{8-\sin(\theta+s+u)}{2(2+\cos(\theta+s+u))}+\dfrac{8+\sin(\theta+s-u)}{2(2+\cos(\theta+s-u))}\bigg)^2\\
        &\hspace{8.3em}(2+\cos(\theta+s+u))d\theta du\\
        &=\dfrac{451}{48\sqrt{3}}-2\approx 3.4247,
    \end{aligned}
\end{equation*}
and the complete entropy production rate $$\bar{e}_p=\dfrac{1}{2\pi}\int_{0}^{2\pi}(e_p)_sds=\dfrac{451}{48\sqrt{3}}-2.$$

    For the rotation numbers, we observe that the first Betti number of the manifold $\mathbb{S}^1$ is $1$, and $\alpha_1=d\theta$. Then the rotation number around the circle is 
    \begin{equation*}
        \begin{aligned}
            r_1&=\dfrac{1}{2\pi\cdot4\pi}\int_{0}^{2\pi}\int_{0}^{2\pi} (2+\cos(\theta+u))\left(-1+\dfrac{8-\sin(\theta+u)}{2(2+\cos(\theta+u))}\right)\\
            &\hspace{8.7em}-\dfrac{1}{2}\Pian{\theta}(2+\cos(\theta+u)) d\theta du\\
            &=1.
        \end{aligned}
    \end{equation*}   

    The time-averaged drift vector $X$ defined in \autoref{thm:circdecomp} is  
    $$X=\left(\dfrac{1}{2\pi}\int_{0}^{2\pi}\left(-1+\dfrac{8-\sin(\theta+u)}{2(2+\cos(\theta+u))}\right)du\right)\Pian{\theta}=\left(\dfrac{4}{\sqrt{3}}-1\right)\Pian{\theta},$$
    then $X_{*}=\left(\dfrac{4}{\sqrt{3}}-1\right)d\theta+0+0$, $a_1=\dfrac{4}{\sqrt{3}}-1$, $r_0=0$. So $2\sum\limits_{k=1}^{b_1}a_kr_k=2\times \left(-1+\dfrac{4}{\sqrt{3}}\right)\times 1=-2+\dfrac{8}{\sqrt{3}}$, $2r_0=0$, 
    and the time inhomogeneity part 
    \begin{equation*}
        \begin{aligned}
            I&=\dfrac{1}{4\pi\cdot 2(2\pi)^2}\int_{[0,2\pi]^2}\int_{0}^{2\pi}\left(\dfrac{8-\sin(\theta+u)}{2(2+\cos(\theta+u))}-\dfrac{8-\sin(\theta+s)}{2(2+\cos(\theta+s))}\right)^2\\
            &\hspace{12em}(2+\cos(\theta+s))d\theta dsdu\\
            &=\dfrac{67}{48\sqrt{3}}.
        \end{aligned}
    \end{equation*}

    Thus, $\bar{e}_p=\dfrac{451}{48\sqrt{3}}-2=\dfrac{67}{48\sqrt{3}}+\left(\dfrac{8}{\sqrt{3}}-2\right)+0=I+2\sum\limits_{k=1}^{b_1}a_kr_k+2r_0$, which verifies that \autoref{thm:circdecomp} holds in this example.

\section{Comparison Between Two Entropy Production Rates}\label{sec:compeprs}
For time-periodic driven diffusion processes, Singh and Wynants \cite{SW2010} defined the \emph{total average entropy production rate} from the probability flux 
\begin{equation}
    \hat{e}_p=\dfrac{1}{T}\int_{0}^{T}\int_M \left<J_t,\left(\dfrac{1}{2}\rho_tA_t\right)^{-1}J_t\right>dxdt,
\end{equation}
where $J_t=\rho_t \hat{b}_t-\dfrac{1}{2}A_t(\nabla\rho_t)$ is the probability flux.

One can check that when $A$ and $b$ are time-independent, $\hat{e}_p=(e_p)_s$ for every $s$, 
so both of $\hat{e}_p$ and $\bar{e}_p$ defined in (\ref{eq:completeep}) can be regarded as extensions of the entropy production rate for time-periodic diffusions. However, 
comparing $\bar{e}_p$ with $\hat{e}_p$, we have 
\begin{proposition}
    Neither $\bar{e}_p \leq \hat{e}_p$ nor $\bar{e}_p \ge \hat{e}_p$ holds in general. In fact, all three relations $\bar{e}_p>\hat{e}_p$, $\bar{e}_p<\hat{e}_p$, and $\bar{e}_p=\hat{e}_p$ can occur.
\end{proposition}

\begin{proof}
    In \autoref{sec:mainexample}, we have shown a case where $\bar{e}_p>\hat{e}_p$. 
    We have proven in \autoref{sec:circdecomposition} that when the diffusion coefficient $A_t=A$ is time-independent, 
    \begin{equation}
        \bar{e}_p=\dfrac{1}{T^2}\int_{0}^{T}\int_{0}^{T}\int_M \left(\dfrac{1}{2}\left<A^{-1}(\hat{b}_{s}+\hat{b}_{u}),\hat{b}_{s}+\hat{b}_{u}\right>+\nabla\cdot \hat{b}_{u}\right)\rho_{s}dxdsdu.
    \end{equation}
    Similarly, when the diffusion coefficient $A_t=A$ is time-independent, 
    \begin{equation*}
        \begin{aligned}
            \hat{e}_p&=\dfrac{2}{T}\int_{0}^{T}\int_M \left<\rho_t\hat{b}_t-\dfrac{1}{2}A\nabla\rho_t,(\rho_tA)^{-1}\left(\rho_t\hat{b}_t-\dfrac{1}{2}A\nabla\rho_t\right)\right>dxdt\\
            &=\dfrac{2}{T}\int_{0}^{T}\int_M \left<A^{-1}\hat{b}_t,\rho_t\hat{b}_t-\dfrac{1}{2}A\nabla\rho_t\right>dxdt+\dfrac{1}{T}\int_{0}^{T}\int_M \left(-\Pian{t}\rho_t\right)\ln\rho_t dxdt\\
            &=\dfrac{1}{T}\int_{0}^{T}\int_M \left(2\left<A^{-1}\hat{b}_t,\hat{b}_t\right>+\nabla\cdot\hat{b}_t\right)\rho_t dxdt,
        \end{aligned}
    \end{equation*}
    and when $b_u$ is time-independent, $\hat{e}_p=\bar{e}_p$.

    Now we construct an example where $\hat{e}_p>\bar{e}_p$. Consider a diffusion process on the circle $\mathbb{S}^1=\{(\cos\theta,\sin\theta):\theta\in[0,2\pi)\}$ endowed with Riemannian metric $\langle\dfrac{\partial}{\partial\theta},\dfrac{\partial}{\partial\theta}\rangle=1$. 
    For $f_u$ periodic and smooth in $\mathbb{S}_{T}$, 
    let the process be defined by coefficients $A_u=I_1$ (the identity operator), 
    $b_u=(\sin u)\Pian{\theta}$, which have time period $T=2\pi$. 
    One can verify that $$d\rho_u=\dfrac{1}{2\pi}d\theta$$
    is the periodic invariant distribution. 
    Then 
    $$\bar{e}_p=\dfrac{1}{2(2\pi)^2}\int_{0}^{2\pi}\int_{0}^{2\pi} (\sin s+\sin u)^2dsdu=\dfrac{1}{2},$$
    $$\hat{e}_p=\dfrac{1}{2\pi}\int_{0}^{2\pi} 2(\sin t)^{2} dt=1,$$
    so $\bar{e}_p<\hat{e}_p$ in this case. 
\end{proof}

\appendix

\section{Appendix}\label{appendix}

\begin{theorem}\label{operatorforms}
    For vector fields $b$ and $V^i$, $i=1,\cdots,D$,
    the operator $\mathcal{A} f=\dfrac{1}{2}\sum\limits_{i=1}^{D}\langle V^i ,\nabla_{V^i}\nabla f\rangle+bf$ with diffusion tensor $\mathbf{A}$ can be written as $\dfrac{1}{2}\nabla\cdot(A(\nabla f))+\hat{b}f$, 
    where $\hat{b}=b-\dfrac{1}{2}\mathrm{tr}(\nabla \mathbf{A})$, and its adjoint $\mathcal{A}^{*}$ acts on $C^{\infty}(M)$ as $\mathcal{A}^{*}f=\dfrac{1}{2}\nabla\cdot(A(\nabla f))-\nabla\cdot(f\hat{b})$.
\end{theorem}
\begin{proof}
    For $X,Y\in \Gamma(TM),\omega\in\Gamma(T^* M)$, 
    \begin{equation*}
        \begin{aligned}
            &\omega(\nabla_X(A(Y)))=X(\omega(A(Y)))-(\nabla_X\omega)(A(Y))\\
            =&X(\mathbf{A}(Y,\omega))-\mathbf{A}(Y,\nabla_X \omega)=\mathbf{A}(\nabla_X Y,\omega)+\nabla_X \mathbf{A}(Y,\omega)\\
            =&\omega(A(\nabla_X Y))+\nabla_X \mathbf{A}(Y,\omega).
        \end{aligned}
    \end{equation*}

    Denote $\nabla_X \mathbf{A}(Y)$ the vector field satisfying $\omega(\nabla_X \mathbf{A}(Y))=\nabla_X \mathbf{A}(Y,\omega)$. Then we have 
    $\nabla_X (A(Y))=A(\nabla_X Y)+(\nabla_X \mathbf{A})(Y)$, so 
    \begin{equation*}
    \begin{aligned}
        \mathcal{A} f&=\dfrac{1}{2}\sum\limits_{i=1}^{D}\langle V^i ,\nabla_{V^i}\nabla f\rangle+bf\\
        &=\dfrac{1}{2}\sum\limits_{i=1}^{D}\langle A^{-1}(V^i),A(\nabla_{V^i}\nabla f)\rangle+bf\\
        &=\dfrac{1}{2}\sum\limits_{i=1}^{D}\langle A^{-1}(V^i),\nabla_{V^i}(A\nabla f)-(\nabla_{V^i}\mathbf{A})(\nabla f)\rangle+bf\\
        &=\dfrac{1}{2}\nabla\cdot(A(\nabla f))+(b-\dfrac{1}{2}\mathrm{tr}(\nabla\mathbf{A}))f=\dfrac{1}{2}\nabla\cdot(A(\nabla f))+\hat{b}f.
    \end{aligned}
\end{equation*}

Now we derive the expression of $\mathcal{A}^{*}$. For every $f,g\in C^{\infty}(M)$, 
\begin{equation*}
    \begin{aligned}
         &\int_M g\mathcal{A}^* fdx=\int_M f\mathcal{A} gdx=\int_M \dfrac{1}{2}f\nabla\cdot(A(\nabla g))+f\hat{b}(g)dx\\
        =&-\int_M \dfrac{1}{2}\langle\nabla f,A(\nabla g)\rangle dx+\int_M \left(\nabla\cdot(gf\hat{b})-g\nabla\cdot(f\hat{b})\right)dx\\
        =&\int_M g\left(\dfrac{1}{2}\nabla\cdot(A(\nabla f))-\nabla\cdot(f\hat{b})\right)dx,
    \end{aligned}
\end{equation*}
so $\mathcal{A}^* f=\dfrac{1}{2}\nabla\cdot(A(\nabla f))-\nabla\cdot(f\hat{b})$.
\end{proof}

\begin{theorem}\label{gradatpoint}
    For every point $p\in M$ and tangent vector $W$ at $p$, there exists a smooth function $f$ on $M$ such that $(\nabla f)(p)=W$.
\end{theorem}
\begin{proof}
    There exists a local coordinate $(U_p,\phi,x^i)$ at a neighborhood of $p$. 
    WLOG we assume $\phi(p)=\mathbf{0}$ and $\phi^{-1}(B(0,2))\subset U_p$. $T_pM$ has a basis $\{e_i\}$ satisfies 
    $\langle \dfrac{\partial}{\partial x^i},e_j\rangle=\delta_{ij}$. 
    Then $W$ can be expressed as $w^ie_i$.

    The function $f$ on $M$
    $$f(q)=
    \begin{cases}
        \left(\sum\limits_{i=1}^{d} w^ix^i(q)\right)\exp\left(-\dfrac{2\sum\limits_{i=1}^{d}(x^i(q))^2}
        {1-\sum\limits_{i=1}^{d}(x^i(q))^2}\right) & 
        \sum\limits_{i=1}^{d}\left(x^i(q)\right)^2<1,\\
        0 & \rm{otherwise}
    \end{cases}$$
    is a smooth function with $\dfrac{\partial f}{\partial x^i}(p)=w^i\cdot 1+\left(\sum\limits_{j=1}^{d}w^jx^j\right)\cdot 0=w^i$,  
    so $i=1,\cdots,d$, $\langle\nabla f,\dfrac{\partial f}{\partial x^i}\rangle(p)=w^i$, $(\nabla f)(p)=\sum\limits_{i=1}^{d}w^ie_i=W$.
\end{proof}
\begin{remark}
    The proof does not depend on the compactness of $M$, so \autoref{gradatpoint} also holds for noncompact manifolds.
\end{remark}

\begin{theorem}\label{nowhereequal}
    Given two smooth positive definite $(1,1)$-tensors $\mathbf{A},\mathbf{B}$ on a compact manifold. If $\{x:\mathbf{A}|_x=\mathbf{B}|_x\}$ is a Lebesgue null set, 
    then there exists $f\in C^{\infty}(M)$ such that $\{x:\langle A(\nabla f),\nabla f\rangle=\langle B(\nabla f),\nabla f\rangle\}$ is also a 
    Lebesgue null set.
\end{theorem}
\begin{proof}
    Denote $f^{j}_{p}(q)$ the function $f$ we introduced in \autoref{gradatpoint} with $w^i=\delta_{ij}$. Then $(\nabla f^{j}_{p})(p)=e_j$, 
    $\Omega(\nabla f^{1}_{p},\cdots,\nabla f^{d}_{p})(p)=\det\left((\langle e_i,e_j\rangle)_{i,j=1}^{d}\right)\neq 0$, so there exists a open set $V_p$ 
    containing $p$ such that the volume form $\Omega(\nabla f^{1}_{p},\cdots,\nabla f^{d}_{p})(q)\neq 0$ for every $q\in V_p$, hence the linear span of 
    $(\nabla f^{j}_{p})_{j=1}^{d}$ is $T_q M$ for every $q\in V_p$. Notice that $\{V_p,p\in M\}$ is a cover of the compact manifold $M$, so there exists $p_1,\cdots,p_N\in M$ such that 
    $\mathop{\bigcup}\limits_{n=1}^{N}V_{p_n}=M$. 

    Let $U_{jn}$, $j=1,\cdots,d$, $n=1,\cdots,N$ be independent random variables with uniform distribution on $[1,2]$, $g=\sum\limits_{n=1}^{N}\sum\limits_{i=1}^{d}U_{jn}f^{j}_{p_n}$. Then 
    \begin{equation*}
        \begin{aligned}
            &E\int_M 1_{\{\langle A(\nabla g),\nabla g\rangle=\langle B(\nabla g),\nabla g\rangle\}}dx\\
            =&\int_M P\left(\left\{\left<(A-B)\left(\sum\limits_{n,j}U_{jn}\nabla f^{j}_{p_n}\right),\sum\limits_{n,j}U_{jn}\nabla f^{j}_{p_n}
            \right>=0\right\}\right)dx.
        \end{aligned}
    \end{equation*}
    
    When $A(x)\neq B(x)$, there exist $W\in T_x M$ such that $\langle (A-B)(W),W\rangle\neq 0$. For every point $x\in M$, there exists $n_x$ 
    such that $x\in V_{p_{n_x}}$, so the linear span of $\left\{(\nabla f_{p_{n_x}}^{j})(x)\right\}_{j=1}^{d}$ is $T_x M$, and there exist $w_j$ such that 
    $\sum\limits_{j=1}^{d}w_j\nabla f_{p_{n_x}}^{j}(x)=W$. Since $W\neq 0$, $w_j$ cannot all equal to $0$. Suppose $w_k\neq 0$. Then 
    \begin{equation*}
        \begin{aligned}\label{ineqAB}
            &P\left(\left\{\left<(A-B)\left(\sum\limits_{n,j}U_{jn}\nabla f^{j}_{p_n}\right),\sum\limits_{n,j}U_{jn}\nabla f^{j}_{p_n}
            \right>=0\right\}\right)\\
            = & \int_{[1,2]^{dN}}1_{\left\{\left<(A-B)\left(\sum\limits_{n,j}u_{jn}\nabla f^{j}_{p_n}\right),\sum\limits_{n,j}u_{jn}\nabla f^{j}_{p_n}
            \right>=0\right\}}du_{11}\cdots du_{dN}\\
            \le & \int_{[1,2]^{d(N-1)}}\int_{K}\int_{1/w_k}^{2/w_k}
            1_{\left\{h=0\right\}}w_k dt\prod\limits_{j\ne k}du_{jn_x}\prod\limits_{\substack{n\neq n_x\\1\le j\le d}}du_{jn},
        \end{aligned}
    \end{equation*}
where 
    $h(t,u_{11},\cdots,\widehat{u_{kn_x}},\cdots u_{dN})=\left<(A-B)\eta,\eta\right>$, 
    $K=\prod\limits_{j\neq k}[1-\left|\dfrac{w_j}{w_k}\right|,2+\left|\dfrac{w_j}{w_k}\right|]$, 
    \begin{equation*}
        \begin{aligned}
            \eta&=\sum\limits_{\substack{n\neq n_x\\1\le j\le d}}u_{jn}\nabla f^{j}_{p_n}+tw_k\nabla f^{k}_{p_{n_x}}+
            \sum\limits_{j\neq k}(u_{jn_x}+tw_j)\nabla f^{j}_{p_{n_x}}\\
            &=\sum\limits_{(n,j)\neq (n_x,k)}u_{jn}\nabla f^{j}_{p_n}+tW.
        \end{aligned}
    \end{equation*}

    Notice that $h$ is a quadratic function with respect to $t$, and the coefficient of its squared term is $\langle (A-B)W,W\rangle\neq 0$. So for fixed $u$, 
    $\{t:h=0\}$ contains no more than two elements, so the last integral is $0$. 

    Thus, we have $$E\int_M 1_{\{\langle A(\nabla g),\nabla g\rangle=\langle B(\nabla g),\nabla g\rangle\}}dx=\int_M 1_{\left\{A(x)=B(x)\right\}}dx=0,$$
    hence $\{x:\langle A(\nabla g),\nabla g\rangle=\langle B(\nabla g),\nabla g\rangle\}$ is almost surely a Lebesgue null set, so there must be a 
    choice of $U_{jn}$ such that $g=\sum\limits_{n=1}^{N}\sum\limits_{j=1}^{d}U_{jn}f^{j}_{p_n}$ satisfies \autoref{nowhereequal}.
\end{proof}
\begin{remark}
    By employing similar methods, we can establish the same result for noncompact Riemannian manifolds,  
    while the only difference is that we need to select a \emph{countable} set of points $p_n$ such that 
    $\{V_{p_n}\}$ covers $M$ and $\{U_{p_n}\}$ is locally finite. (This result can be seen in the proof of the 
    existence of partition of unity in \cite{GTM94}.)
    Then the sum $\sum\limits_{n,j}U_{jn}f^{j}_{p_n}$ is locally finite, so $g=\sum\limits_{n,j}U_{jn}f^{j}_{p_n}$ is smooth, and 
    its gradient is $\sum\limits_{n,j}U_{jn}\nabla f^{j}_{p_n}$, hence the proof also works for noncompact case.
\end{remark}



\bibliographystyle{plain}\bibliography{paper001.bib}

\end{document}